\documentclass[11pt]{amsart}
\usepackage[a4paper]{geometry}
\usepackage{amssymb,enumerate,colonequals}
\usepackage{multirow}
\usepackage{mathrsfs} 
\usepackage[section]{placeins}
\usepackage{MnSymbol}
\usepackage{tabularray}
\usepackage{extarrows}
\usepackage{lscape}
\usepackage[OT2,T1]{fontenc}
\usepackage{color}

\usepackage[
        colorlinks, citecolor=darkgreen,
        backref,
        pdfauthor={Elvira Lupoian},
]{hyperref}

\usepackage{comment}
\usepackage{multirow}
\usepackage[table]{xcolor}
\usepackage{tabularray}
\usepackage{longtable}
\usepackage{hyperref}
\hypersetup{
    colorlinks=true,
    linkcolor=darkgreen,
    filecolor=magenta,      
    urlcolor=darkgreen,
    pdftitle={Overleaf Example},
    pdfpagemode=FullScreen,
    }

\usepackage{amsmath}
\usepackage{amsthm}
\usepackage{amssymb}
\usepackage{tikz-cd}
\usepackage{tikz}
\usepackage{tabularx}
\usepackage{hyperref}
\usepackage{cleveref}

\newcommand{\Q}{\mathbb{Q}}

\newcommand{\Z}{\mathbb{Z}}
\newcommand{\Qbar}{{\overline{\Q}}}

\DeclareMathOperator{\Ann}{Ann}

\DeclareMathOperator{\num}{num}

\DeclareMathOperator{\End}{End}

\DeclareMathOperator{\Frob}{Frob}
\DeclareMathOperator{\Gal}{Gal}

\DeclareMathOperator{\Hom}{Hom}

\DeclareMathOperator{\im}{im}

\DeclareMathOperator{\reg}{reg}

\DeclareMathOperator{\Spec}{Spec}

\DeclareMathOperator{\tr}{tr}

\newcommand{\tors}{{\operatorname{tors}}}

\newcommand{\GalQ}{{\Gal}(\Qbar/\Q)}
\newcommand{\GL}{\operatorname{GL}}

\newcommand{\SL}{\operatorname{SL}}

\newcommand{\isom}{\simeq}

\numberwithin{equation}{subsection}

\newtheorem{thm}{Theorem}[subsection]
\newtheorem{lem}[thm]{Lemma}
\newtheorem{prop}[thm]{Proposition}
\newtheorem{cor}[thm]{Corollary}

\newtheorem*{conj}{Conjecture}
\newtheorem*{qn}{Question}
\theoremstyle{definition}
\newtheorem{defn}[thm]{Definition}

\newtheorem*{Ack}{Acknowledgements}

\newtheorem*{thm2}{Theorem}
\theoremstyle{remark}

\theoremstyle{definition}

\theoremstyle{remark}
\newtheorem{remark}[thm]{Remark}

\newenvironment{psmallmatrix}
  {\left(\begin{smallmatrix}}
  {\end{smallmatrix}\right)}

\definecolor{darkgreen}{rgb}{0,0.5,0}

\DeclareRobustCommand{\SkipTocEntry}[5]{}

\begin{document}
\title{Torsion Subgroups of Jacobians of Intermediate Modular Curves}

\begin{abstract}Let $X$ be a modular curve lying between $X_0(N)$ and $X_1(N)$ for a prime $N \ge 5$. In this paper, we prove that the torsion subgroup of the Jacobian of $X$ defined over the field of definition of the cusps is generated by classes of divisors supported on cusps, up to $\ell$-primary torsion dividing $6k$, where $k$ is the degree of the cover $X \rightarrow X_0(N)$.
\end{abstract}

 \author{Elvira Lupoian}

\address{IRMAR, Universit{\'e} de Rennes 1, Rennes, France}
\email{elvira-ludovica.lupoian@univ-rennes.fr}
\date{\today}
 \maketitle

 \tableofcontents
\section{Introduction}
The study of modular Jacobians and their torsion began with Mazur and Ogg, motivated by the problem of understanding rational torsion of elliptic curves. 
 Prominent in Mazur's work is the modular curve $X_0(N)$. Ogg \cite{Ogg} proved that the cuspidal group of $X_0(N)$, that is, the subgroup of the Jacobian $J_0(N)$ generated by differences of cusps, has order the numerator of $\frac{N-1}{12}$, for $N \ge 5$ prime. This was later used by Mazur, in his landmark work \cite{mazur1977modular}, to prove that the entire rational torsion subgroup is generated by cusps. 

\begin{thm2}[Mazur \cite{mazur1977modular}]
 Let $N \ge 5$ be prime. Then $J_0(N)(\Q)_\tors$ is generated by differences of cusps. 
\end{thm2}
A natural question is whether a similar result holds for the Jacobian of $X_0(N)$ for  general level $N$. This question is known as the generalised Ogg conjecture. 
\begin{conj}
  Let $N$ be a positive integer. The rational torsion subgroup of $J_0(N)$ is generated by differences of cusps.   
\end{conj}
Beyond Mazur's theorem in the prime level case, there is significant evidence supporting this conjecture. More precisely,  $J_0(N)(\Q)[p^{\infty}] $, the $p$-primary rational torsion, was proved to be cuspidal in the following cases: 
\begin{itemize}
    \item for $N = q^n$, where $q$ is prime, $q \not \equiv 11 \mod{12}$, $n \ge 1$ and $p \nmid 2q$ by Lorenzini \cite{lorenzini1995torsion};
\item for $N$ square-free and $p \nmid 6N$ by  Ohta \cite{masami2014eisenstein}; this result was recovered by Ribet and Wake \cite{ribet2022another} using a slightly different approach which avoids the explicit computation of the index of the Eisenstein ideal;
\item for general $N$ and $p \ge 5$ such that $p^2 \nmid N$ by  Yoo \cite{yoo2023rational2}. 
\end{itemize}
For the primes excluded in these results, it is in general believed that the $p$-primary torsion is generated by cusps. However, the current methods, namely reduction in the case of Lorenzini and a careful analysis of the Hecke structure in all other cases, do not cover these cases.  Explicit calculations have verified this conjecture.  For $N \in \{ 34, 38, 44, 45, 51, 52, 54, $ $56, 64, 81\}$ by Ozman and Siksek \cite{ozman2019quadratic}, $N \in \{ 43, 53, 61, 67, 73 \} $ by Box \cite{box2021quadratic} and $N \in \{ 42, 55, 63, 72, 75 \}$ by the author \cite{lupoian2024two}.  

More generally, let $X$ be a modular curve attached to a congruence subgroup and let $J$ be its Jacobian variety. By the theorems of Manin and Drinfeld \cite{Manin}, \cite{Drinfeld},  the difference of two cusps defines a torsion point on $J$. This leads to the following natural question. 
 
\begin{qn}
Do there exist number fields $K$ such that $J(K)_{\tors}$ is generated by differences of cusps?  
\end{qn}

When $X = X_1(N)$ with $N \ge 5$ prime and $K = \Q$, a conjecture of Conrad, Edixhoven and Stein \cite{conrad2003j_1} predicts an affirmative answer to this question. This was proved up to $2$-primary torsion by Ohta \cite{ohta2013eisenstein}. The torsion of $J_0(N)$ has also been studied over fields  where cusps are defined, by Ren \cite{ren2021quadratic}, \cite{renJ0N}. 

In this paper, we study the torsion of Jacobians of modular curves lying between $X_0(N)$ and $X_1(N)$ with $N \ge 5$ prime, and we take $K$ to be the field of definition of the cusps. 

\subsection{Main results}
Let $N\ge 5$ be a prime number and $H$ a subgroup of 
$$G := \left(\Z / N \Z \right)^*/\{ \pm 1 \}.$$
We write $X_H(N)$ for the modular curve associated to $H$.
We note that $X_{\{ \pm 1 \}}(N) = X_1(N)$\footnote{In this paper, we work with the model of the modular curve $X_1(N)$ introduced by Katz, denoted by $X_\mu(N)$. This is different to the $X_1(N)$ model, but the two are isomorphic as curves over $\Z[ \frac{1}{N}]$ (and in particular over $\Q)$, and as models over $\Z[\frac{1}{N}, \zeta_N]$} and $X_G(N) = X_0(N)$, and for any subgroup $G$, there are induced covers of curves 
$$X_1(N) \rightarrow X_H(N) \rightarrow X_0(N).$$
Moreover, all modular curves lying between $X_1(N)$ and $X_0(N)$ are of this form. The precise definitions of these curves are given in \S\ref{modularcurves}.

We write  $J_H(N)$ for the Jacobian of $X_H(N)$, and $C_H(N)$ for the \textit{cuspidal group} of $X_H(N)$, that is, the subgroup of the Jacobian generated by differences of cusps. The cusps of $X_H(N)$ are defined over $K_H$, the subfield of $\Q(\zeta_N)^+$ fixed by $H$, where we identify $G$ with $\Gal( \Q(\zeta_p)^+/\Q)$. 
It follows from the Manin-Drinfeld theorem \cite{Manin}, \cite{Drinfeld} that 
$$ C_H(N) \subseteq J_H(N)(K_H)_{\tors}.$$
When $H$ is the subgroup of squares and the genus of $X_H(N)$ is small, the relation between these two groups was investigated in \cite{myXHpaper}. The main results of this paper prove the reverse inclusion for all but finitely many primary torsion orders. 

\begin{thm} \label{mainthm}
Let $N \ge 5$ be a prime number and $H$ a subgroup of $G$ of index $k$. Then 
$$ C_H(N)[p^\infty] = J_H(N)(K_H)[p^\infty]$$
for all primes $p \nmid 6k$.
\end{thm}
For the modular curve $X_1(N)$, we write $C_1(N)$ for the cuspidal group and recall that the cusps are $\Q(\zeta_N)^+$-rational.  
\begin{cor}
 Let $N \ge 5$ be a prime number. Then $$ C_1(N)[p^\infty] = J_1(N)(\Q(\zeta_N)^+)[p^\infty]$$
for all primes $p \nmid 3(N-1)$.  
\end{cor}
Restricting to rational torsion, we combine our result with Ohta's work \cite{ohta2013eisenstein} to obtain the following improvement. 
\begin{thm}
\label{mainthm2}
Let $N \ge 5$ be a prime number and $H$ a subgroup of $G$ of index $k$. Then 
$$ C_H(N)(\Q)[p^\infty] = J_H(N)(\Q)[p^\infty]$$
for all primes $p \nmid 2 \gcd(3k, \frac{N-1}{2k})$.
\end{thm}
The precise orders of $C_H(N)$ and $C_H(N)(\Q)$ are given in \cite{lupoian2026cuspidal}, and we combine these with our main results to obtain the following.

\begin{cor}
  Let  $N \ge 5$ be a prime number and $H$ a proper subgroup of $G$ of index $k$. Then for any prime $p \nmid 6k$
\begin{equation}
   v_p(  J_H(N)(K_H)_{\tors}) = v_p \left( \num ( \frac{p-1}{12k}) \left( \displaystyle \prod_{\chi} \frac{1}{4} B_{2, \chi} \right)^{2} \right),
\end{equation}
and for all primes $p \nmid 2 \gcd(3k, \frac{N-1}{2k})$
\begin{equation}
    v_p(  J_H(N)(\Q)_{\tors}) = v_p \left( \num ( \frac{p-1}{12k}) \left( \displaystyle \prod_{\chi} \frac{1}{4} B_{2, \chi} \right) \right),
\end{equation}
where the product is taken over all non-principal characters in $\hat{G}_H$ and $B_{2, \chi}$ is the second generalised Bernoulli number defined by $\chi$.
\end{cor}

\subsection{Method}
Our strategy is to extend Mazur's method  \cite{mazur1977modular} to our setting and exploit the   Hecke structure of $J_H(N)$. Mazur's argument has four  clear steps, which are roughly as follows.  
\begin{itemize}
    \item[1.] Define an ideal of the Hecke algebra, $\mathcal{I} \subseteq \mathbb{T}$, which annihilates both the rational torsion subgroup, and the cuspidal group. 
    \item[2.] Prove that the ideal is of finite index and compute this index precisely.
    \item[3.] Prove that the index of the ideal equals the order of the cuspidal group. 
    \item[4.] Prove that the rational torsion subgroup is a cyclic $\mathbb{T}/\mathcal{I}$ module. 
\end{itemize}
This is a great oversimplification of Mazur's work. In particular, Mazur works with the $p^\infty$-torsion instead of the whole group, and localises further where required. Note also that, this argument only proves that the $p$-primary rational torsion is supported on cusps for odd primes. The argument for $p=2$ is more complex and requires a precise understanding of maximal $\mu$-type subgroups of $J_0(N)$.

Mazur's argument uses the \textit{Eisenstein ideal}, defined as 
$$\mathcal{I} = \langle T_\ell - 1 - \ell, T_N -1 \ \vert \ \ell \ne N \ \text{prime} \rangle.$$

The Eichler-Shimura relation shows that this ideal annihilates $J_0(N)(\Q)_\tors$. In addition, viewing it as an ideal of the Hecke algebra acting  on weight two modular forms of level $\Gamma_0(N)$, one shows that it is the ideal annihilating the unique normalised weight two Eisenstein series. It is this latter property that allows us to prove that the Eisenstein ideal is of finite index, and that the index is equal to the order of the cuspidal group, away from finitely many primes. 

When generalising this approach to other modular curves, understanding what the appropriate substitute for the Eisenstein ideal is can be one of the trickiest steps, especially when the complex vector space of weight two Eisenstein series is not one dimensional. 
In \cite{ohta2013eisenstein}, Ohta proves that $J_1(N)(\Q)_\tors$ is generated by $0$-cusps, up to $2$-primary torsion. For this argument, it turns out that the correct ideal to consider is that which annihilates Eisenstein series whose residues are supported on $\infty$-cusps. 

In Mazur's case, the cuspidal group is simple, since the curve $X_0(N)$ has two cusps, and the cuspidal group is the difference of the two, with the explicit order as computed by Ogg \cite{Ogg}. As the structure of the cuspidal group becomes more complicated and its order difficult to understand, comparing the entire torsion and cuspidal group is impractical. In such settings, one usually works with a smaller and more tractable piece of the cuspidal group, whose order can be computed explicitly, and use the Hecke structure to track the piece of torsion to which this corresponds. The correct Eisenstein ideals are also identified this way.  This is the strategy of Yoo \cite{yoo2023rational2} and Ren \cite{renJ0N}. 

In this paper, we work with the decomposition of $J_H(N)(K_H)$ into $\mathfrak{m}$-primary pieces. More precisely, we have 
$$ J_H(N)(K_H)_\tors = \displaystyle \bigoplus_{\mathfrak{m} \subseteq \mathbb{T}} J_\mathfrak{m}$$
where the decomposition is over the maximal ideals of the Hecke algebra $\mathbb{T}$ acting on $J_H(N)$, and $J_\mathfrak{m}$ denotes the $\mathfrak{m}$-primary torsion, that is, 
$$ J_\mathfrak{m} = \{ P \in J_H(N)(K_H) \ \vert \ \mathfrak{m}^n P =0  \ \text{for some} \ n \ge 1 \}. $$
Our aim is to show that $J_\mathfrak{m}$ is generated by differences of cusps.

If $\mathfrak{m}$ is of odd residue characteristic and not \textit{Eisenstein}, see \S\ref{repssection} for a precise definition, then $J_\mathfrak{m} =0$; this is \Cref{noneisenstein}. If  $\mathfrak{m}$ is Eisenstein, then we show that one can associate to it an Eisenstein series $E_\mathfrak{m}$. Attached to $E_\mathfrak{m}$ there is:
\begin{itemize}
    \item a subgroup of the cuspidal group $\mathcal{C}(E_\mathfrak{m}) \subseteq C_H(N)$; defined using the residue divisor of the holomorphic differential attached to $E_\mathfrak{m}$;
    \item the ideal which annihilates $E_\mathfrak{m}$, $\mathrm{I}(E_\mathfrak{m})$, the \textit{Eisenstein ideal of $E_\mathfrak{m}$}. 
\end{itemize}
The Eisenstein series $E_\mathfrak{m}$ will turn out to be the usual basis of $\mathcal{E}_2(\Gamma_H(N))$, as defined in \cite[Section 4]{diamond2005first}. 

We use $\mathcal{C}(E_\mathfrak{m})$ to define a cuspidal subgroup $\mathcal{C}$ for which the following hold. 
\begin{itemize}
    \item[(i)] The group $\mathcal{C}$ is annihilated by $\mathrm{I}(E)$. 
    \item[(ii)] The ideal $\mathrm{I}(E)$ is of finite index in the Hecke algebra, and the index is precisely $\vert \mathcal{C} \vert$. 
    \item[(iii)] The $\mathfrak{m}$-primary torsion is contained in $J_\mathfrak{m}$. 
\end{itemize}
We complete our proof by showing that $J_\mathfrak{m}$ has order at most $\vert \mathbb{T}_\mathfrak{m}/\mathrm{I}(E) \vert$. This argument requires the residue characteristic of $\mathfrak{m}$ to be coprime to $6kN$ where $k$ is the index of $H$, and hence only covers the $p$-primary torsion with $p \nmid 6kN$. 
For the $N$-primary torsion, we use Ohta's result \cite{ohta2013eisenstein} and a careful analysis of the Galois action and Fricke involution on $N$-primary torsion points.

\subsection{Overview of the paper}
This paper is organised as follows. In Section \ref{background} we recall key definitions, including modular curves, modular forms over rings and Hecke operators. In Section \ref{cuspidalgroups} we define the cuspidal group attached to an Eisenstein series, and recall key results of Stevens which allow us to compute these groups. We compute the cuspidal groups used in this paper. In Section \ref{eisensteinidealssec} we define Eisenstein ideals attached to Eisenstein series, we show that they are of finite index, and compute this index. In Section \ref{repssection}, we construct the Galois representation attached to a maximal ideal $\mathfrak{m}$ and we show that $J_\mathfrak{m} =0$ when $\mathfrak{m}$ is not Eisenstein. We give a decomposition of this representation when $\mathfrak{m}$ is Eisenstein. In Section \ref{s6}, we prove that $J_\mathfrak{m}$ is supported on cusps for all Eisenstein ideals of residue characteristic coprime to $6kN$. In Section \ref{Nprim}, we prove that the $N$-primary torsion is generated by differences of cusps for $J_\mu(N)$. We prove our main results in Sections \ref{proof1} and \ref{proof2}.

\begin{Ack}
The idea for this project originates from my time as a PhD student and I'm grateful to my supervisors Samir Siksek and Damiano Testa for encouraging me to pursue it. I would also like to thank Andrew Wiles for a very helpful conversation which inspired the argument for $N$-primary torsion and Hwajong Yoo for our discussion about the $k=2$ case. This research was supported by the EPSRC studentship (EP/V520226/1) at the University of Warwick and by the EPSRC Doctoral Prize fellowship EP/W524335/1 and the extension UKRI3030 hosted by University College London. 
\end{Ack}

The work described in this paper has evolved over the period 2023 to 2026, and \cite{lupoian2024torsion}, \cite{lupoian2024two}, \cite{myXHpaper}, \cite{lupoian2026cuspidal} and \cite{lupoian2026modular} have all been leading up to this paper. In this work, LLMs were not used beyond literature searches. The mathematical ideas in this paper and their execution, while inspired by the works of Mazur \cite{mazur1977modular}, Ohta \cite{ohta2013eisenstein}, Yoo \cite{yoo2023rational} and Ren \cite{renJ0N}, are my own. Whilst finalising this manuscript, I became aware that LLMs have been  used to tackle similar problems, and there is a great possibility that they could be used to improve the main result of this paper. Nevertheless, I choose to present this result, and its possible incompleteness, in its current form.

\section*{Notation and conventions}
This section sumamrises the notation and conventions adopted through the paper. It is intended to serves as a reference for the reader and may therefore be skipped on initial reading. All notation and conventions are in introduced in the main text at the point where they are first used.

Throughout this paper, $N \ge  5$ is a prime number, and 
we set $$G := \left( \Z / N \Z \right)/\{ 
\pm 1 \}.$$ 
We take $H$ to be a subgroup of $G$ and  write $G_H$ for the quotient $G/H$. Set $k = \vert G_H \vert$. 
We write $\hat{G}_H$ for the dual space of $G_H$, that is, the group of mod $N$ Dirichlet characters that are trivial when restricted to $H$. 

For any $\Z[\frac{1}{N}]$-algebra $R$, we write $X_H(N)_{/R}$ for the modular curve defined by $H$, and we use the convention $X_H(N) := X_H(N)_{/\Q}$. We write $J_H(N)$ for the Jacobian variety of $X_H(N)$, and $\mathbb{T}$ for the Hecke algebra acting on $J_H(N)$

The cusps of $X_H(N) := X_H(N)_{/Q}$ are rational over the fixed subfield of $\Q(\zeta_N)$
$$ K_H :=  (\Q(\zeta_N)^+)^H$$
where we identify $G$ with the Galois group of $\Q(\zeta_N)^+/\Q$. 

We write $M_2(\Gamma_H(N);R)$ and $S_2(\Gamma_H(N);R)$ for the spaces of weight two modular forms and cusp forms of level $\Gamma_H(N)$ over a ring $R$. The Hecke algebras acting on these spaces are denoted by $\mathbb{T}_m(\Gamma_H(N);R)$ and $\mathbb{T}_s(\Gamma_H(N);R)$. For $R = \Z$ we simply write $\mathbb{T}_m$ and $\mathbb{T}_s$. 
Recall that, $\mathbb{T}$ and $\mathbb{T}_s$ are canonically isomorphic and we identify these algebra throughout this paper. 

For a maximal ideal $\mathfrak{m} \subseteq \mathbb{T}_s$, the corresponding Galois representation is denoted by $\rho_\mathfrak{m}$, see \Cref{representationconstruction}. We write $k_{\mathfrak{m}} = \mathbb{T}_s/\mathfrak{m}$ for the residue field and $\ell_\mathfrak{m}$ for the characteristic of $k_\mathfrak{m}$.

There are several primes appearing in our arguments, and we use the following convention. 
\begin{itemize}
    \item $N$ is the fixed level;
    \item $\ell_{\mathfrak{m}}$ or $\ell$ is reserved for the residue characteristic of a maximal ideal $\mathfrak{m}$;
    \item $p$, $q$ will be working primes in our arguments. 
\end{itemize}

\section{Modular curves and modular forms} \label{background}
Throughout this paper, $N \ge  5$ is a prime number, and 
we set $$G := \left( \Z / N \Z \right)/\{ 
\pm 1 \}.$$ 
We take $H$ to be a subgroup of $G$ and  write $G_H$ for the quotient $G/H$. Set $k = \vert G_H \vert$. 
In this section, we take $R$ to be a $\Z[\frac{1}{N}]$
-algebra, unless stated otherwise. 

\subsection{Intermediate modular curves} \label{modularcurves}
In this section, we recall the definitions of the moduli schemes $X_\mu(N)_{/R}$, $X_0(N)_{/R}$ and $X_H(N)_{/R}$. We refer the reader to the classical references \cite{katz1973p} and \cite{katz1985arithmetic} for the precise details of this beautiful theory. Excellent summaries of these works are also provided in 
\cite[Section 2]{ohta2013eisenstein} and \cite[Section 8]{diamondim}. 

Let $X_{\mu}(N)_{/R}$ be the fine moduli scheme classifying pairs $(E, \alpha)$, where
\begin{itemize}
    \item  $E_{/S}$ is a generalised elliptic curve\footnote{ This is either a genuine elliptic curve or a N{\'e}ron polygon.} over an $R$-scheme $S$;
    \item  $\alpha: \mu_N \rightarrow E^{\reg}$ \footnote{We write $E^{\reg}$ for the smooth locus of $E_{/S}$ } is a closed immersion of $S$-group schemes, whose image intersects every irreducible component of the smooth locus of $E_{/S}$. 
\end{itemize}
The scheme $X_\mu(N)_{/R}$ is a proper, smooth and geometrically irreducible curve over $R$. We write $Y_\mu(N)_{/R}$ for the open subscheme of $X_\mu(N)_{/R}$ which classifies $(E, \alpha)$ as above, where $E_{/S}$ is a genuine elliptic curve.

Let $X_0(N)_{/R}$ be the coarse moduli scheme classifying pairs $(E, C)$, where 
\begin{itemize}
    \item  $E_{/S}$ is a generalised elliptic curve over an $R$-scheme $S$;
    \item  $C$ is a locally free subgroup scheme of $E$ of rank $N$.
\end{itemize}
We write $Y_0(N)_{/R}$ for the open subscheme of $X_0(N)_{/R}$ classifying genuine elliptic curves.

Any $d \in G$ defines an automorphism of $X_\mu(N)_{/R}$, 
$$ \langle d \rangle : X_\mu(N)_{/R} \rightarrow X_\mu(N)_{/R}, (E, \alpha) \mapsto (E, d \alpha)$$
over $X_0(N)_{/R}$. This is well defined since multiplication $-1$ is trivial on the points of $X_\mu(N)_{/R}$. We say that $\langle d \rangle$ is the \textit{Diamond operator} defined by $d$. 

The curve $X_\mu(N)_{/R}$ is a Galois cover of $X_0(N)_{/R}$, with Galois group isomorphic to $G$ via Diamond operators. For any subgroup $H \subseteq G$, we define 
$$ X_H(N)_{/R} := X_\mu(N)_{/R}/H$$
the curve obtained by taking the quotient of $X_\mu(N)_{/R}$ by the action of $H$. This is a proper and geometrically irreducible curve over $R$, and it is also smooth over $R$ by \cite[Proposition 1.6]{liu1999models} and references thereafter. 

\begin{defn}
 The \textit{intermediate modular curve} defined by $H$ over $R$ is $X_H(N)_{/R}$.   
\end{defn}
We write $Y_H(N)_{/R}$ for the image of $Y_\mu(N)_{/R}$ in the quotient. Note that, $X_{\{ \pm 1 \} (N)_{/R}} = X_\mu(N)_{/R}$ and $X_G(N)_{/R} = X_0(N)_{/R}$, and that there are quotient maps, defined over $R$, 
$$X_\mu(N)_{/R}  \rightarrow X_H(N)_{/R} \rightarrow X_0(N)_{/R}$$
where the first map has degree $k = \vert G_H \vert$ and the second has degree $h = \vert H \vert$. 

\begin{defn}
 The scheme of \textit{cusps} of $X_H(N)_{/R}$ is the reduced and closed subscheme of $X_H(N)_{/R}$, 
$$ C_H(N)_{/R} := X_H(N)_{/R} \setminus Y_H(N)_{/R}.$$  
\end{defn}
This is a finite and {\'e}tale scheme over $R$. When $H = G$, we write $C_0(N)_{/R}$ for the scheme of cusps of $X_0(N)_{/R}$, and recall that it is the disjoint union of two copies of $\Spec R$, usually called $0$ and $\infty$. These can be explicitly described in terms of N{\'e}ron polygons, see \cite[Example 9.3.4]{diamondim} for details. 

For a general subgroup $H$, we write $C_H^\infty(N)_{/R}$ (resp. $C_H^0(N)_{/R}$) for the inverse image of $\infty$ (resp. $0$) under the quotient map $X_H(N)_{/R} \rightarrow X_0(N)_{/R}$. It follows that 
$$ C_H(N)_{/R} = C_H^\infty(N)_{/R} \bigsqcup C_H^0(N)_{/R}.$$
We refer to the points of $C_H^\infty(N)_{/R}$ (resp. $C_H^0(N)_{/R}$) as the $\infty$ (resp. $0$) cusps of $X_H(N)_{/R}$. The schemes $C_H(N)_{/R}$, $C_H^\infty(N)_{/R}$ and $C_H^0(N)_{/R}$ can also be viewed as effective Cartier divisors on $X_\mu(N)_{/R}$.

\begin{remark}
 The curve $X_\mu(N)_{/R}$ is defined in this section differs from the curve $X_1(N)_{/R}$, typically defined as the moduli scheme parametrising generalised elliptic curves with a section of order $N$.  These are models of the same modular curves.  We chose to work with the model $X_\mu(N)_{/R}$ as this is the language used by Katz \cite{katz1973p} to define modular forms over rings. The two schemes are isomorphic over $\Z[\frac{1}{N}]$, and they are isomorphic as models of modular curves over $\Z[\frac{1}{N}, \zeta_N]$.
\end{remark}

\subsection{Modular forms over rings} In this section, we give a brief overview of the geometric definition of modular forms over rings. The reader should consult \cite{katz1973p} and  \cite[Section 12.3]{diamondim} for a more comprehensive description.  
As $X_\mu(N)_{/R}$ is a fine moduli scheme, there exists a universal elliptic curve 
$$ \pi : \mathcal{E}_1(N)_{/R} \rightarrow X_\mu(N)_{/R}.$$
We write $\omega_{/R}$ for the pullback along the zero section $X_\mu(N)_{/R} \rightarrow \mathcal{E}_1(N)$ of the sheaf $\Omega_{\mathcal{E}_1(N)/X_1(N)}^1 $ of relative differentials. This is an invertible sheaf on $X_\mu(N)_{/R}$. 
\begin{defn}
    The \textit{space of weight two modular forms of level $\Gamma_1(N)$ over $R$} is defined as
$$M_2(\Gamma_1(N);R) := H^0(X_\mu(N)_{/R}, \omega_{/R}^{\otimes 2}) $$
and the subspace of cusp forms is defined as  
$$S_2(\Gamma_1(N);R) := H^0(X_\mu(N)_{/R}, \omega_{/R}^{\otimes 2}(-C_1(N)_{/R})$$
where $C_1(N)/R$ is the scheme of cusps of $X_\mu(N)_{/R}$.
\end{defn}
In the case of $ R = \mathbb{C}$, these spaces are naturally identified with the complex vector spaces of weight two modular forms  and cusp forms, $\mathcal{M}_2(\Gamma_1(N))$ and $ \mathcal{S}_2(\Gamma_1(N))$,  of level $\Gamma_1(N)$, as defined in \cite[Chapter 1]{diamond2005first}.

The Kodaira-Spencer isomorphism gives 
\begin{equation}
    \omega^{\otimes 2}_{/R} \cong \Omega^1_{/R}(C_{1/R})
\end{equation}
where $\Omega_{/R}^1 := \Omega_{X_{\mu}(N)_{/R}/R}^1$ and $C_{1/R}$ is the subscheme of cusps of $X_\mu(N)_{/R}$. This induces an isomorphisms
\begin{align}\label{KSisoforms}
   M_2(\Gamma_1(N); R)  & \cong H^0(X_\mu(N)_{/R}, \Omega^1_{/R}(C_{1/R} )); \\
    S_2(\Gamma_1(N);R) & \cong   H^0(X_\mu(N)_{/R}, \Omega^1_{/R}).
\end{align}
Let $H$ be a subgroup of $G$.  The action of $H$ on $X_H(N)_{/R}$ induces an action on $H^0(X_1(N)_{/R}, \omega^{\otimes 2} )$, and we can therefore define invariant subspaces with respect to this action. 
\begin{defn}
 The \textit{space of weight two modular forms of level $\Gamma_H(N)$ over $R$} is 
 $$M_2(\Gamma_H(N); R) = M_2(\Gamma_1(N); R)^H $$
 and the \textit{space of weight two cusp forms of level $\Gamma_H(N)$ over $R$} is 
 $$ S_2(\Gamma_H(N);R) := S_2(\Gamma_1(N); R)^H.$$
\end{defn}
When $R = \mathbb{C}$, we identify these spaces with the complex vector spaces of weight two modular forms and cusp forms, $\mathcal{M}_2(\Gamma_H(N))$ and $\mathcal{S}_2(\Gamma_H(N))$ of level $\Gamma_H(N) $, where the congruence subgroup $\Gamma_H(N)$ of $\SL_2(\Z)$ is defined as 
$$ \Gamma_H(N) := \{ \begin{psmallmatrix}
     a & b \\ c & d
\end{psmallmatrix} \in \Gamma_0(N) \ \vert \ a \mod{N} \in H \}. $$

\begin{prop} \label{basechangeprop}
For any $\Z[\frac{1}{N}]$-algebra $R$ the natural maps 
\begin{align*}
    & \displaystyle M_2(\Gamma_H(N); \Z[\frac{1}{N}])  \otimes_{\Z[\frac{1}{N}]} R \rightarrow M_2(\Gamma_H(N); R); \\
     & \displaystyle S_2(\Gamma_H(N); \Z[\frac{1}{N}])  \otimes_{\Z[\frac{1}{N}]} R \rightarrow S_2(\Gamma_H(N); R);
\end{align*}
are isomorphisms. 
\end{prop}
\begin{proof}
    This follows from \cite[Proposition 1.1.8]{ohta2013eisenstein}, \cite[Proposition 1.2.11]{masami2014eisenstein} and \cite[Theorem 12.3.2]{diamondim}
\end{proof}

Evaluating $f \in M_2(\Gamma_H(N); R)$ on the Tate curve $\text{Tate(q)}$ gives the classical $q$-expansion mapping
\begin{equation} \label{qexps1}
    \varphi : M_2(\Gamma_H(N); R) \rightarrow R[[q]] 
\end{equation}
and its restriction to cusp forms
\begin{equation} \label{qexps2}
  S_2(\Gamma_H(N); R) \rightarrow q R[[q]].  
\end{equation}
We write $f(q) := \varphi(f)$ for any $f \in M_2(\Gamma_H(N);R)$. 
\begin{prop}
  The $q$-expansion maps \eqref{qexps1}, \eqref{qexps2} are injective. \end{prop}
\begin{proof}
 This follows from the fact that the  $q$-expansion maps on $X_\mu(N)_{/R}$ are injective, see \cite[Section 12.3]{diamondim}.  
\end{proof}

\begin{cor}
    Let $R_0$ be a $\Z[\frac{1}{N}]$-su balgebra of $R$ and $f \in M_2(\Gamma_H(N);R)$. Then $f \in M_2(\Gamma_H(N);R_0)$ if and only if $f(q) \in R_0[[q]]$. The analogous statement holds for cusp forms. 
\end{cor}

\begin{proof}
 This follows from Ohta's result \cite[Proposition 1.1.10]{ohta2013eisenstein} for $H = \{ \pm 1 \}$.    
\end{proof}

We define 
\begin{align}
  M_2(\Gamma_H(N); \Z) & := \{ f \in  M_2(\Gamma_H(N); \Z [ \frac{1}{N}]) \ \vert \ f(q) \in \Z[[q]] \}; \\  
 S_2(\Gamma_H(N); \Z) & := \{ f \in  S_2(\Gamma_H(N); \Z [ \frac{1}{N}]) \ \vert \ f(q) \in q \Z[[q]] \};\\
\end{align}
and for any ring $R$, we set 
\begin{align}
   M_2(\Gamma_H(N); R ) & :=   M_2(\Gamma_H(N); \Z)  \otimes_{\Z} R; \\
S_2(\Gamma_H(N); R ) & :=   S_2(\Gamma_H(N); \Z)  \otimes_{\Z} R.
\end{align}
These definitions clearly commute with base change of rings. Moreover, they coincide  with the previous definitions when $R$ is a $\Z[\frac{1}{N}]$-algebra by \Cref{basechangeprop}.

\subsection{Hecke operators} \label{2.3}
Suppose $R$ is a $\Z[1/N]$-algebra. Recall that any $a \in G$ induces an automorphism of $X_\mu(N)_{/R}$, defined by 
$$\langle a \rangle (E, \alpha) = (E, a \alpha).$$
It follows that any $a \in G_H$ induces an automorphism of $X_H(N)_{/R}$, denoted by $\langle a \rangle$ also. We call $\langle a \rangle$ the \textit{Diamond operator} defined by $a$. 

Let $p$ be a prime number and write $X_\mu(N,p)_{/R}$ for the moduli scheme classifying $(E, \alpha, C)$ where 
\begin{itemize}
    \item $(E, \alpha ) \in X_\mu(N)_{/R}$;
    \item $C$ is a locally free subgroup scheme of $E'$ of rank $p$;
\end{itemize}
such that  $\text{Im}(\alpha) \cap C = 0$\footnote{This condition  holds automatically for $p \ne N$}. 
There are two morphisms:
$$ \pi_1 : X_\mu(N, p)_{/R} \rightarrow X_\mu(N)_{/R}, (E, \alpha , C) \mapsto (E, \alpha );$$
$$ \pi_2 : X_\mu(N, p)_{/R} \rightarrow X_\mu(N)_{/R}, (E, \alpha , C) \mapsto (E/C, \alpha');$$
where $\alpha'$ is the composition of $\alpha$ with the quotient map $E \rightarrow E/C$.
This defines a correspondence on $X_\mu(N)_{/R}$, 
$$ 
\begin{tikzcd}
& X_\mu(N; p) \arrow[dl, "\pi_1", swap] \arrow[dr, "\pi_2"] & \\
X_\mu(N) & & X_\mu(N)
\end{tikzcd}
$$
which we call the \textit{Hecke correspondence} $T_{p}$.

The group $G_H$ naturally acts on the correspondence $T_p$ by acting on $X_{\mu}(N; p)$ via 
$$ \phi_d : X_{\mu}(N; p) \rightarrow X_{\mu}(N; p) \ \ (E, \alpha, C) \mapsto (E, d \alpha, C) $$
for all $ d \in G_H$, and by composing  $\phi_d$ with each $\pi_i$. Therefore, $T_{p}$ descends to a correspondence on $X_H(N)_{/R}$, which we also denote by $T_{p}$. 

We now describe endomorphisms of $M_2(\Gamma_H(N); \Q)$ and $S_2(\Gamma_H(N); \Q)$. For any $f \in M_2(\Gamma_H(N); \Q)$, we write $\omega_f$ for the corresponding differential (via \eqref{KSisoforms}). We define 
\begin{align}
   \langle d \rangle (\omega_f)  & := \langle d \rangle^* \omega_f; \\
   T_\ell (\omega_f) & := (\pi_1)_* \circ (\pi_2)^* (\omega_f)
\end{align}
where the subscript and superscript $*$ denote the pullback and pushforward of differentials. 
These endomorphisms preserve the spaces $M_2(\Gamma_H(N); \Z)$ and $S_2(\Gamma_H(N); \Z)$, see \cite[Section 12.4]{diamondim}, and thus they induce endomorphisms of $M_2(\Gamma_H(N); R)$ and $S_2(\Gamma_H(N); R)$ for any ring $R$. 

\begin{defn} Let $R$ be a ring. The \textit{Hecke algebra} acting on $S_2(\Gamma_H(N); R)$ is the $R$-subalgebra of $\End(S_2(\Gamma_H(N); R)) $ generated by all $\langle d \rangle $ and $T_\ell$, and it is denoted by $ \mathbb{T}_s(\Gamma_H(N); R)$. 
    The \textit{Hecke algebra} acting on $M_2(\Gamma_H(N); R)$ is the $R$-subalgebra of $\End(M_2(\Gamma_H(N); R)) $ generated by all $\langle d \rangle $ and $T_\ell$, and it is denoted by $ \mathbb{T}_m(\Gamma_H(N); R)$. 
\end{defn}
We write $\mathbb{T}_s$ for $ \mathbb{T}_s(\Gamma_H(N); \Z)$ and $\mathbb{T}_m$ for $ \mathbb{T}_m(\Gamma_H(N); \Z)$ . 

Let $J_H(N)$ be the Jacobian variety of $X_H(N) := X_H(N)_{/Q}$. The automorphisms $\langle a \rangle $ of $X_H(N)$ and Hecke correspondences $T_p$ induce (by Albanese functionality) endomorphisms of $J_H(N)$ over $\Q$. 
\begin{defn}
    The \textit{Hecke algebra} acting on $J_H(N)$ is the subalgebra of $\End(J_H(N)) $ generated by all $\langle d \rangle $ and $T_p$, and it is denoted by $ \mathbb{T}$. 
\end{defn}

The cotangent space of $J_H(N)$ at the origin is canonically isomorphic to $H^0(X_H(N)_{/\Q}, \Omega^1_{/\Q})$, and the covariant action of $\langle a \rangle$ and $T_p$ on the cotangent space corresponds to the actions of $\langle a \rangle$ and $T_p$ defined on differentials.  Therefore, the Hecke algebras $\mathbb{T}$ and $\mathbb{T}_s$ are canonically isomorphic, and we identify them throughout this paper.

In addition to the endomorphisms defined in this section, we recall the definition of the Fricke involution on the curve. Fix a primitive $N$th root of unity $\zeta_N$ and let $R$ be a $\Z[\frac{1}{N}, \zeta_N]$-algebra. Consider the automorphism of $X_\mu(N)_{/R}$ defined on the points of $Y_\mu(N)_{/R}$ by 
$$ (E, \alpha) \mapsto (E', \alpha') $$
where $E' = E/\alpha(\mu_N)$ and $\alpha'$ sends $\zeta_N$ to the image $t \in E$ sanctifying $e_N(\alpha(\zeta), t) =1$.
We denote the endomorphism on both $X_\mu(N)_{/R}$ and $J_{\mu}(N)_{/R}$ by $w$, and note that it descends to an automorphism of $X_H(N)_{/R}$ and $J_H(N)_{/R}$. 

\subsection{Duality}
Let $R$ be any ring. For any $f \in S_2(\Gamma_H(N);R)$ we write 
$$ f(q) = \displaystyle \sum_{n \ge 1} a_n(f) q^n$$
for its $q$-expansion. 

There natural pairing
\begin{equation} \label{pairing}
    \langle, \rangle : S_2(\Gamma_H(N);R) \times \mathbb{T}_s(\Gamma_H(N); R) \rightarrow R
\end{equation}
defined by $\langle f, T \rangle := a_1(T(f))$. When $\Gamma_H(N) = \Gamma_1(N)$ this is known to be perfect, see \cite[Section 2.3]{ohta2013eisenstein}.   

\begin{prop} \label{duality1}
   The pairing \eqref{pairing} is perfect for any ring $R$. 
\end{prop}
\begin{proof}
  This is \cite[Proposition 12.4.13]{diamondim} and references thereafter.  
\end{proof}

\subsection{Cusps} \label{2.4}
We end this section with an explicit description of the points of $C_H(N)_{/\Q}(\Qbar)$, and the action of Hecke operators on these cusps. 

The cusps $C_H(N)_{/\Q}(\Qbar)$ are classically identified with $\mathbb{P}^1(\Q)/\Gamma_H(N)$, and in our setting, this gives $2k$ cusps in total (where $k$ is the index of $H$): 
\begin{itemize}
    \item the cusps $P_a$, represented by $\frac{a}{N}$ with $a \in G_H$; 
    \item the cusps $Q_a$, represented by $\frac{N}{a}$ with $a \in G_H$.
\end{itemize}
In this model, the cusps $P_a$ lie above $\infty \in X_0(N)_{/\Q}$ and are defined over $\Q$, and the $\Q_a$ lie above $0$ and are defined over $K_H := \left( \Q(\zeta_N)^+ \right)^H$. 

The actions of Hecke operators on cusps can be computed directly from the definitions (for instance, see  \cite[Section 2.2]{ohta2013eisenstein}) and we find 
\begin{align}
    & wP_a = Q_a; \\
   & \langle d \rangle P_a = P_{d^{-1}a},\ \  \langle  d\rangle Q_a = Q_{da}; \\
   & T_\ell P_a = (\ell  + \langle \ell \rangle) P_a, \ \ T_\ell Q_a = (\ell \langle \ell \rangle + 1) Q_a \ \text{for any prime} \ \ell \ne N;\\
   & T_NP_a = NP_a, \ \ T_NQ_a = Q_a + \displaystyle \frac{N-1}{k} \sum_{b \in G_H} P_b;
   \end{align}
for all $a, d \in G_H$. 

It will become apparent in the sections that follow that the cusps $P_a$ are $\Q$-rational, whilst the $Q_a$ are defined over 
$ K_H = \left( \Q(\zeta_N)^{+} \right)^H$, where we identify $G$ with the Galois group $\Gal(\Q(\zeta_N)^+/\Q)$. We will not use this fact explicitly, but we highlight this as a key difference between $X_\mu(N)$ and the other model of $X_1(N)$, for which the $0$-cusps are rational. 

\section{Cuspidal groups} \label{cuspidalgroups}
In this section, we define the cuspidal group $\mathcal{C}_\Gamma(E)$ associated with an Eisenstein series $E$ of level $\Gamma$. We study these groups and their orders for the Eisenstein series $ E_2, E_{2, \chi}$ and $E_2^\chi$, as defined in \S\ref{eisensteinseriessec}. 

As in the previous section, we let $N \ge 5$ be a prime number and let $H \subseteq G$ be a subgroup. We define $\Hat{G}{_H}$ to be the character group of $G_H$, that is, the Dirichlet characters modulo $N$, that are trivial when restricted to $H$. 

\subsection{A basis of Eisenstein series} \label{eisensteinseriessec}
We write $\mathcal{M}_2(\Gamma_H(N))$ for the complex vector space of weight $2$ modular forms of level $\Gamma_H(N)$, and $\mathcal{S}_2(\Gamma_H(N))$ (resp. $\mathcal{E}_2(\Gamma_H(N))$) for the subspace of cusp forms (resp. Eisenstein series). Recall that 
$$ \mathcal{M}_2(\Gamma_H(N)) = \mathcal{S}_2(\Gamma_H(N)) \oplus \mathcal{E}_2(\Gamma_H(N))$$
where the orthogonality is with respect to the Petersson inner product \cite[Section 5.4]{diamond2005first}.  

The inclusions $\Gamma_1(N) \subseteq \Gamma_H(N) \subseteq \Gamma_0(N)$ induce $$ \mathcal{M}_2(\Gamma_0(N)) \subseteq \mathcal{M}_2(\Gamma_H(N)) \subseteq \mathcal{M}_2(\Gamma_1(N))
$$
which restrict to inclusions of the subspace of cusp forms (resp. Eisenstein series). We use this to give an explicit basis of $\mathcal{E}_2(\Gamma_H(N))$.

For any $\bar{v} = (c_v, d_v)  \in \left( \Z / N \Z \right)^{2}$ of order $N$, we define 
\begin{equation} \label{G2v}
    G_2^{\bar{v}}(\tau) = \displaystyle \sum _{\substack{(c,d) \equiv \bar{v} \mod{N}, \\  (c,d) \ne (0,0)}} \frac{1}{(c \tau + d)^2}
\end{equation}
and note that for any $\gamma \in \text{SL}_2(\Z)$, $G_2^{\overline{v}}([\gamma]_2)(\tau) = G_2^{\overline{v \cdot \gamma}}(\tau)$, see \cite[Section 4.6]{diamond2005first}.
For any even, non-trivial Dirichlet character $\chi$ modulo $N$, we set
\begin{equation}
    E_2^{\chi} (\tau) := \frac{1}{2c_2} \displaystyle \sum_{c=0}^{N-1} \sum_{d=0}^{N-1} \chi(c) G_2^{\overline{(c,d)}}(\tau) \ \text{and} \ E_{2, \chi}(\tau) := \frac{N^2}{2c_2 g(\overline{\chi})} \displaystyle \sum_{c=0}^{N-1} \overline{\chi}(c)G_2^{\overline{(0,c)}}(\tau)
\end{equation}
where $c_2= -4 \pi^2 $ and $g(\psi)$ is the Gauss sum of a Dirichlet character $\psi$. Moreover, we set 
\begin{equation} \label{G2}
   G_2(\tau) = \displaystyle \sum _{\substack{(c,d) \in \mathbb{Z}^2, \\ (c,d) \ne (0,0)}} \frac{1}{(c \tau + d)^2} 
\end{equation}
and define 
\begin{equation} \label{E2}
   E_2(\tau) := \frac{1}{2c_2}(G_2(\tau) - NG_2(N\tau)).
\end{equation}
\begin{prop}\label{Eisensteinseriesprop} Let $H$ be a subgroup of $G$ of index $k$.   The $2k-1$ functions $E_2, E_{2,\chi}, E_2^{\chi}$, with $\chi \in \Hat{G}_H$, $\chi \ne \chi_0$ form a basis for the complex vector space $\mathcal{E}_2(\Gamma_H(N))$.  
\end{prop}
\begin{proof}
 If $H = \{ \pm 1 \}$, this is \cite[Theorem 4.6.2]{diamond2005first}. Since $\mathcal{E}_2(\Gamma_H(N)) \subseteq \mathcal{E}_2(\Gamma_1(N))$, we use this basis to find a basis for $\mathcal{E}_2(\Gamma_H(N))$. First, note that $E_2(\tau) \in \mathcal{E}_2(\Gamma_0(N)) \subseteq \mathcal{E}_2(\Gamma_H(N))$ as showed in \cite[Section 1.2]{diamond2005first}.

 For any $ \gamma = \begin{psmallmatrix}
     a_1 & a_2 \\ a_3 & a_4
 \end{psmallmatrix} \in \Gamma_H(N)$, an elementary calculation shows

\begin{itemize}
    \item $E_2^{\chi}([\gamma]_2)(\tau) = \overline{\chi}(a_1) E_2^{\chi}(\tau);$
    \item $E_{2, \chi}([\gamma]_2)(\tau) = \chi(a_4) E_{2, \chi}(\tau);$
\end{itemize}
   and thus $E_{2, \chi}, E_2^{\chi}$ are weight $2$ Eisenstein series of level $\Gamma_H(N)$ if and only if $\chi  \in \Hat{G}_H$. There are $2k-2$ such functions, and along with $E_2$, this gives $2k-1$ linearly independent elements of $\mathcal{E}_2(\Gamma_H(N))$. Moreover, by \cite{diamond2005first}, $ \text{dim}_{\mathbb{C}} \mathcal{E}_2(\Gamma_H(N)) = 2k-1$, and thus our claim follows. 
\end{proof}
The $q$-expansions (about $\infty$) of these Eisenstein series are
\begin{align}
 E_2(q) & = \frac{N-1}{24} + \displaystyle \sum_{n=1}^\infty \left( \sum_{0 < t \mid n, N \nmid t} t \right) q^n \\   
 E_{2, \chi}(q) & = - \frac{B_{2,\chi}}{4} + \displaystyle \sum_{n=1}^\infty \left( \sum_{0 < t \mid n} \chi(t) t \right) q^n \\
 E_2^\chi(q)  & =  \displaystyle \sum_{n=1}^\infty \left( \sum_{0 < t \mid n} \chi \left(\frac{n}{t}\right) t \right) q^n 
\end{align}

where $B_{2, \chi}$ is the second generalised Bernoulli number with character $\chi$, defined as 
$$ B_{2, \chi} = N \displaystyle \sum_{a=0}^{N-1} \chi(a) B_2\left(\frac{a}{N} \right)   $$
where $B_2(x) = x^2 -x + \frac{1}{6}$ is the second Bernoulli polynomial. 

\subsection{Cuspidal groups and Eisenstein series}
The cuspidal group attached to an Eisenstein series was first introduced by Stevens \cite{stevens2012arithmetic}, \cite{stevens1985cuspidal}. In this section, we give a brief overview of definitions and key results.

Let $\Gamma$ be a congruence subgroup of $\SL_2(\Z)$,  $X_{\Gamma}$ the complete modular curve attached to $\Gamma$ and let $Y_{\Gamma}$ be the open modular curve. Let $E$ be an Eisenstein series of level $\Gamma$ and weight two. We write $\omega_\Gamma(E)$ for the $1$-form on the complete modular curve $X_\Gamma$ defined by $E$, that is, the $\Gamma$-invariant differential whose pull-back to $\mathbb{H}$ is $E(z)dz$. Note that $\omega_{\Gamma}(E)$ is holomorphic on $Y_{\Gamma}$, with possible simple poles at cusps. 
\begin{defn}
 The \textit{residual divisor} of $E$ is   
 \begin{equation}
     \delta_{\Gamma}(E) = \displaystyle \sum_{x \in X_\Gamma, \text{cusp}} r_{\Gamma, E}(x) \cdot [x]
 \end{equation}
    where $r_{\Gamma,E}(x) := 2 \pi i \text{Res}_x(\omega_{\Gamma}(E))$ and $ \text{Res}_x(\omega_{\Gamma}(E))$ is the residue of $\omega_{\Gamma}(E)$ at the cusp $x$.  The \textit{group of residues} of $E$,  denoted $\mathcal{R}_{\Gamma}(E)$, is the $\Z$-submodule of $\mathbb{C}$ generated by the coefficients of $\delta_\Gamma(E)$.
   \end{defn} 
    We write $ \mathcal{R}_{\Gamma}(E)^{\vee}$ for the dual module of $ \mathcal{R}_{\Gamma}(E)$, that is,
    \begin{equation}
   \mathcal{R}_{\Gamma}(E)^{\vee}:= \text{Hom}(\mathcal{R}_\Gamma(E), \mathbb{Z}).     
    \end{equation}

\begin{defn}
The \textit{cuspidal group}  $\mathcal{C}_{\Gamma}(E)$ associated to $E$ is the subgroup of the Jacobian defined as 
\begin{equation}
  \mathcal{C}_{\Gamma} (E) := \langle [\phi(\delta_{\Gamma}(E))] \ \vert \ \phi \in \mathcal{R}_{\Gamma}(E)^{\vee} \rangle   
\end{equation}
where $\phi(\delta_{\Gamma}(E))$ is the divisor obtained by applying $\phi$ to the coefficients of $\delta_{\Gamma}(E)$.
\end{defn}
To compute $\mathcal{C}_\Gamma(E)$, Stevens relates it explicitly to the group of \textit{periods} of $E$, defined as follows. Integration of the $1$-form $\omega_{\Gamma}(E)$ induces a homomorphism
\begin{equation}
 \varphi_E : H_1(Y_{\Gamma}, \mathbb{Z}) \rightarrow \mathbb{C}, \ \  [ \gamma ] \mapsto \int_{\gamma} \omega_\Gamma (E)    
\end{equation}
where $[\gamma] $ denotes the class of a loop $\gamma$ in $H_1(Y_\Gamma, \Z)$.
\begin{defn}
    The \textit{group of periods of $E$}, denoted by $\mathcal{P}_{\Gamma}(E)$,  is the image of $\varphi_E$. 
\end{defn}
 Observe that $\mathcal{R}_{\Gamma}(E) \subset \mathcal{P}_{\Gamma}(E)$, since $r_{\Gamma,x}(E)$ is the integral of $\omega_E$ over a cycle about the cusp $x$. We write $A_{\Gamma}(E)$ for the quotient $\mathcal{P}_\Gamma(E)/\mathcal{R}_\Gamma(E)$.  The following results are proved in \cite[Section 1]{stevens1985cuspidal} for $\Gamma= \Gamma_0(N), \Gamma_1(N)$. The proofs of these particular results carry over for arbitrary congruence subgroups $\Gamma$, and we briefly review them here for the reader's convenience. 
\begin{lem}[Stevens, Proposition 1.1(b) \cite{stevens1985cuspidal}]
\label{lem: finite A}
  For any $E \in \mathcal{E}_2(\Gamma)$, $A_{\Gamma}(E)$ is a finite group.   
\end{lem}

\begin{proof}
By Manin-Drinfeld the group $A_\Gamma(E)$ is torsion, and since $\mathcal{P}_\Gamma(E)$ is finitely generated, the statement follows.     
\end{proof}

\begin{prop}[Stevens, Theorem 1.2(a) \cite{stevens1985cuspidal}] \label{prop: duality}
For any $E \in \mathcal{E}_2(\Gamma)$, there exists a canonical perfect pairing 
\begin{equation}
   \mathcal{C}_\Gamma(E) \times A_{\Gamma}(E) \rightarrow \mathbb{Q}/\mathbb{Z}. 
\end{equation}
\end{prop}

\begin{proof}
Any $\phi \in \mathcal{R}_{\Gamma}(E)^{\vee}$ extends uniquely to a map 
$$ \phi : \mathcal{P}_\Gamma(E) \rightarrow \Q$$
by Lemma \ref{lem: finite A}. This gives a natural pairing 
$$ D_\Gamma \times A_\Gamma(E) \rightarrow \Q/\Z $$
where $D_\Gamma$ is the subgroup of the group of degree $0$ divisors supported on cusps, generated by $\phi (\delta_\Gamma(E))$ for $\phi \in \mathcal{R}_\Gamma(E)^{\vee}$. As $ \phi (\delta_\Gamma(E))$ is a principal divisor, if and only if, $\phi(\mathcal{P}_\Gamma(E)) \subseteq \Z$, this induces a perfect pairing 
$$\mathcal{C}_\Gamma(E) \times A_\Gamma(E) \rightarrow \Q/\Z$$
as claimed. 
\end{proof}

Therefore, to determine $\mathcal{C}_{\Gamma}(E)$, it suffices to compute $\mathcal{R}_{\Gamma}(E)$ and $\mathcal{P}_{\Gamma}(E)$. The module $\mathcal{R}_{\Gamma}(E)$ can be computed directly from the $q$-expansions of $E$ at the cusps due to the following result.
\begin{lem}[Stevens, Theorem 1.3(a) \cite{stevens1985cuspidal}]
\label{lem:stevensresidues}
    For any $E \in \mathcal{E}_2(\Gamma)$ and cusp $x \in X_\Gamma$ 
    \begin{equation}
      r_{\Gamma, E}(x) = e_x a_0(E[\gamma_x]_2)   
    \end{equation}
where $e_x$ is the ramification index of $x$ over $X(1)$, $\gamma_x \in SL_2(\mathbb{Z)}$ is a matrix such that $\gamma_x \cdot (i \infty)$ is a representative of the cusp $x$ and $a_0(E[\gamma_x]_2)$ is the constant term in the $q$-expansion of $E[\gamma_x]_2$\footnote{$[\gamma]_2$ is used to denote the slash $2$ operator in this case}.
\end{lem}

For $\Gamma = \Gamma_1(N)$, the group of periods can be computed using special values of twisted $L$-functions. We briefly review this here.  

Let $\eta$ be a Dirichlet character of conductor $m_{\eta}$, satisfying $\gcd(m_{\eta}, N) =1$, and let $L(E, \eta, s)$ be the $L$-function of $E$ twisted by $\eta$. The \textit{special value of $L(E, \eta, s)$} is defined as 
\begin{equation}
\Lambda(E, \eta, 1) :=  \frac{g(\Bar{\eta})}{2 \pi i }L(E, \eta, 1)     
\end{equation}
where $g(\eta)$ is the Gauss sum of $\eta$. For any odd prime $p$, let $\chi_p $ be the quadratic character of conductor $p$, defined by the Legendre symbol at $p$, $ \chi_p(a) = \left( \frac{a}{p} \right)$ . For any primitive non-quadratic Dirichlet character $\eta$ whose conductor is a power of an odd prime $\ell$ define   
$$\Lambda_{\pm}(E, \eta, 1) = \frac{1}{2}(\Lambda(E, \eta, 1) \pm \Lambda(E, \eta \chi_\ell, 1)).$$

Let $S$ be any set of prime numbers satisfying:
\begin{align}
    &  p \equiv 3 \mod{4}, \gcd(p, N) =1 \text{for all} \ p  \in S; \label{S1}\\
    & S \ \text{ intersects every arithmetic progression of the form} \  \{ -1 + Nkr \ \vert \ r \in \Z \}. \label{S2}
\end{align}
For any such set $S$, we write  $\mathfrak{X}_S$ for the set of non-quadratic, primitive Dirichlet characters whose conductor is a prime in $S$.  

\begin{thm}[Stevens, Theorem 1.3 (b) \cite{stevens1985cuspidal}] \label{prop:stevensperiods}
   Let $E \in \mathcal{E}_2(\Gamma_1(N))$, $M$ a finitely generated $\Z$-submodule of $\mathbb{C}$ and $S$ any set of primes as above. Then $\mathcal{P}_{\Gamma}(E) \subseteq M$ if and only if,
   \begin{itemize}
       \item[(i)] $\mathcal{R}_{\Gamma_1(N)}(E) \subseteq M$;
       \item[(ii)] $ \Lambda_{\pm}(E, \chi, 1) \in M[\chi, \frac{1}{m_{\chi}}]$ for all $\chi \in \mathfrak{X}_S$. 
   \end{itemize}
\end{thm}
In addition to this, we recall some classical facts about generalised Bernoulli numbers, used in our calculations of periods. 
\begin{lem}[Stevens, Theorem 4.2 \cite{stevens1985cuspidal}] \label{bernoullifacts}
Let $\epsilon$ be a primitive Dirichlet character of conductor $M$, and $m \nmid M$ an odd prime. Let $\mathfrak{p} \subset \Bar{\mathbb{Q}}$ be a prime not  dividing $m$. Then
\begin{itemize}
    \item[(i)] for any prime number $\ell$, there exist infinitely many Dirichlet characters of conductor a power of $m$ such that $\mathfrak{p} \nmid ( 1 - \chi(\ell))$;
    \item[(ii)] if $m \equiv 3 \mod{4}$ and $\chi$ is any non-quadratic Dirichlet character whose conductor is a power of $m$, then $\frac{1}{2}B_{1, \epsilon \chi} \in \Z[ \epsilon, \chi, \frac{1}{m}];$
    \item[(iii)] for all but finitely many Dirichlet characters $\chi$ whose conductor is a power of $m$ and such that $\chi(-1) = - \epsilon(-1)$, $ \frac{1}{2}B_{1, \epsilon \chi}$ is a $\mathfrak{p}$-unit. 
\end{itemize}
\end{lem}

\subsection{Residues}  \label{residuessec}
In this section, we determine the residues of the Eisenstein series defined in at the beginning of this section. 

\begin{lem} \label{lem: constantterms} Let $N$ be a prime, $ H$ a subgroup of $G$ and $\chi \in \hat{G}_H$. Then for any $\gamma = \begin{psmallmatrix}
    a & b \\ c& d 
\end{psmallmatrix} \in \SL_2(\Z)$ we have 
    \begin{itemize}
        \item[(i)] $ a_0(E_2([\gamma]_2)) = \begin{cases}
           \frac{N-1}{24} \ \text{if} \ N \mid c ;\\
           \frac{1-N}{24N} \ \text{if} \ N  \nmid c ;
        \end{cases}$ \\
        \item[(ii)]   $ a_0(E_2^{\chi}([\gamma]_2)) = \begin{cases}
           -\frac{g(\chi) \chi(c)}{N^2} \left( \frac{B_{2, \overline{\chi}}}{4} \right) \ \ \text{if} \ N \nmid c ;\\
           \phantom{-}0 \phantom{\frac{g(\chi) \chi(c)}{N^2} \left( \frac{B_{2, \overline{\chi}}}{4} \right)} \ \text{if} \ N \mid c ;
        \end{cases}$\\   
               \item[(iii)]  $ a_0(E_{2,\chi}([\gamma]_2)) = \begin{cases}
           - \overline{\chi}(a) \left( \frac{B_{2,\chi}}{4} \right) \ \ \ \ \text{if} \ N \mid c ;\\
           \phantom{-} 0 \phantom{ -\overline{\chi}(a) \left( \frac{B_{2,\chi}}{4} \right)}  \  \text{if} \  N \nmid c.
        \end{cases}$\\   
                \end{itemize}
\end{lem}
\begin{proof}
   To prove (i), recall that $E_2(\tau) = \frac{1}{-8 \pi^2}(G_2(\tau) - NG_2(N\tau))$ with $G_2(\tau)$ as in \eqref{G2}. 
   Explicitly computing $\frac{G_2(\gamma \tau)}{(c \tau +d)^2}$, we find that the constant term is $2 \zeta(2)$. Similarly, the constant term of  $\frac{G_2(N \gamma \tau)}{(c \tau +d)^2}$ is $\frac{2 \zeta(2)}{N^2}$ if $ N \nmid c$, and it is $2 \zeta (2)$ otherwise, hence our claim follows. 
For (ii), we recall that 
$$E_2^\chi(\tau) = \displaystyle \frac{1}{-8 \pi^2} \sum_{\alpha=0}^{N-1} \sum_{\beta =0}^{N-1} \chi(\alpha) G_{2}^{\overline{(\alpha, \beta)}}(\tau) $$  
with $G_{2}^{\overline{(\alpha, \beta)}}(\tau) $ defined in \eqref{G2v}. 
The constant term of $E_2^{\chi}[\gamma]_2$ corresponds to pairs $(\alpha, \beta)$ such that $\alpha a + \beta b \equiv 0 \mod{N}$. If $a \equiv 0 \mod{N}$ this corresponds to $\beta =0$ and $1 \le  \alpha \le N -1 $ and thus the constant term is 
\begin{equation*}
\begin{split}
    \frac{-1}{8 \pi^2} \displaystyle \sum_{\alpha =1}^{N-1} \chi(\alpha) \sum_{k \equiv b \alpha \mod{N}} \frac{1}{k^2}  & = \frac{-1}{ 8\pi^2} \displaystyle \sum_{\alpha =1}^{N-1} \chi(-c) \sum_{k \equiv b \alpha \mod{N}} \frac{\chi(\alpha b)}{k^2}  \\
    & = \frac{-\chi(c)}{8 \pi^2} \sum_{n \in \Z, n \ne 0} \frac{\chi(n)}{n^2} \\
    & = \frac{\chi(c)}{-4 \pi^2} L(2, \chi)
    \end{split}
\end{equation*}
where the first equality uses the fact that $-bc \equiv 1 \mod{N}$, and the last equality follows from the definition of the Dirichlet $L$-series $L(s,\chi)$ attached to $\chi$. This is clearly $0$ if $c \equiv 0 \mod{N}$.

If $ a \not \equiv 0 \mod{N}$, then if $c \equiv 0 \mod{N}$, the only possibility is $\alpha =0$ and hence the constant term is $0$. If $c \not \equiv 0 \mod{N}$, then for all $ 1 \le \alpha \le N-1$, we must have $ \beta \equiv - \alpha a c^{-1} \mod{N}$, where $c^{-1}$ is the multiplicative inverse of $c$ modulo $N$,  and the constant term is 
\begin{equation*}
 \displaystyle  \frac{-1}{8 \pi^2} \displaystyle \sum_{\alpha =1}^{N-1} \chi(\alpha) \sum_{k \equiv b \alpha - \alpha aadc^{-1} \mod{N}} \frac{1}{k^2}   
\end{equation*}
and manipulating this as in the previous case, we get $ \frac{\chi(c)}{-4\pi^2}L(2, \chi)$.  The functional equation for even characters \cite[page 121]{diamond2005first} shows that 
$$ L (2, \chi) = \frac{-2 \pi^2}{N^2} g(\chi) L(-1, \overline{\chi}) = \frac{\pi^2}{N^2} g(\chi) B_{2, \overline{\chi}} $$
with the last equality being a consequence of the fact that $L(1-k, \psi) = -B_{k, \psi}/k$, see \cite[page 137]{diamond2005first}. This completes the proof of (ii). The calculation for $E_{2, \chi}$ is very similar.  
\end{proof}

We identify $C_H(N)_{/\Q}(\Qbar)$ with $\mathbb{P}^1(\Q)/\Gamma_H(N)$, and it follows by \S\ref{2.4} that our cusps are represented by $ \frac{a}{N}$ and $\frac{N}{b}$, as $a,b$ range over a set of representatives of $G_H$.  We fix a set, $T$, of representatives for $G_H$ and we write  
\begin{itemize}
    \item $P_a$ for the cusp represented by $\frac{a}{N}$ for $a \in T$; 
    \item $Q_a$ for the cusp represented by $\frac{N}{a}$ for $a \in T$; 
\end{itemize}
Their ramification indices over $X(1)$ are 
$$ e_{P_a} =1 \ \text{and} \ e_{Q_a} =N $$
for all $a \in T$. Moreover, for any $a \in T$, there exist $a_a, b_a, c_a, d_a \in \Z$ such that 
$$ \gamma_a = \begin{psmallmatrix}
 a & a_a \\
 N & b_a
\end{psmallmatrix} \in \SL_2(\Z) \ \text{and} \  \Tilde{\gamma_a} = \begin{psmallmatrix}
    N & c_a \\ a & d_a
\end{psmallmatrix} \in \SL_2(\Z)$$
and they satisfy $$ \gamma_a( \infty i ) = \frac{a}{N} \ \text{and} \ \Tilde{\gamma}_a( \infty i ) = \frac{N}{a}.$$ 

In what follows we write $\Z[\chi]$ for the $ \Z$-module generated by the values of a Dirichlet character $\chi$. 
\begin{prop} \label{residuescomps}
Let $N \ge 13 $ be a prime number and $H$ a subgroup of $G$. For any $ \chi \in \hat{G}_H$ we have:
\begin{itemize}
    \item[(i)] $\mathcal{R}_{\Gamma_H(N)}(E_2) = \left( \frac{N-1}{24} \right) \mathbb{Z};$\\
    \item[(ii)] $\mathcal{R}_{\Gamma_H(N)}(E_2^{\chi}) = \frac{g(\chi)}{N} \frac{B_{2, \bar{\chi}}}{4} \Z[\chi];$\\
    \item[(iii)]$\mathcal{R}_{\Gamma_H(N)}(E_{2,\chi}) = \frac{B_{2, \chi}}{4} \Z[\chi].$
    \end{itemize}
\end{prop} 

\begin{proof}
The residues at all cusps are computable by Lemmata \ref{lem:stevensresidues} and \ref{lem: constantterms}. 

Note that (i) follows immediately from these results, the set of representatives of cusps defined above and the matrices $\gamma_a$, $\Tilde{\gamma_a}$. 

For (ii) and (iii), it follows that $R_{\Gamma_H(N)}(E_2^{\chi})$, resp. $R_{\Gamma_H(N)}(E_{2,\chi})$, is the $\Z$-submodule of $\mathbb{C}$ generated by   $-\frac{g(\chi) \chi(a)}{N} \left( \frac{B_{2, \overline{\chi}}}{4} \right)$ for $ a \in T$, resp. $- \overline{\chi}(a) \left( \frac{B_{2,\chi}}{4} \right)$ for $a \in T$. Our claims follows since $\chi(a)$ and $\Bar{\chi} (a)$ range over all the possible values $\chi$ and $\Bar{\chi}$ as we range over $a \in T$.  
\end{proof}
\begin{remark}
Note that there is no explicit dependence on the subgroup $H$ in the above result, and hence for all $E \in \mathcal{E}_2(\Gamma_H(N))$, $ \mathcal{C}_{\Gamma_1(N)}(E) = \mathcal{C}_{\Gamma_H(N)}(E)$. 
\end{remark}

\subsection{The cuspidal groups $\mathcal{C}_{\Gamma_1(N)}(E)$}
In this section, we compute the cuspidal groups $\mathcal{C}_{\Gamma_1(N)}(E)$. The residue group was determined in the previous subsection. We now focus on the group of periods.  We begin with some preliminary lemmata. 
\begin{lem} Let $N$ be a prime number and  $ \chi$ a non-principal even Dirichlet character of conductor $N$. For any  Dirichlet character $\eta$ of conductor coprime to $N$ and integer $s \ge 1$ we have 
\begin{itemize}
    \item[(i)] $L(E_2, \eta, s) = ( 1  - \eta(N)N^{s-1})L(s-1, \eta) L(s, \eta)$; \\
    \item[(ii)] $L(E_2^\chi, \eta, s) = L(s, \eta \chi) L(s-1, \eta)$; \\
    \item[(iii)] $L(E_{2, \chi}, \eta, s) = L(s, \chi \eta) L(s-1, \eta)$.
\end{itemize}
\end{lem}

\begin{proof}
 These are elementary calculations and follow from the definition the twisted $L$-function and $L$-functions of Dirichlet characters. We prove (i) and note that the remaining cases are very similar. Note that 
 $$ \displaystyle L(s, \eta)L(s-1, \eta) =  \sum_{n \ge 1} \frac{\eta(n)}{n^s} \sum_{m \ge 1} \frac{\eta(m)}{m^{s-1}} = \sum_{k \ge 1} \left( \sum_{\ell \vert k} \frac{\eta(\ell)}{\ell^s} \frac{\eta(k/\ell)}{(k/\ell)^{s-1}} \right)  = \sum_{k \ge 1 } \left( \sum_{0< \ell \mid k} \frac{k}{\ell} \right) \frac{\eta(k)}{k^s}$$
 and splitting the inner sum by $N \vert \ell$ and $N \nmid \ell$, we get 
 $$L(E_2, \eta, s) + \eta(N)N^{1-s}L(s, \eta)L(s-1, \eta)$$
which completes our proof.
\end{proof}

\begin{lem} \label{factorisationoflfns}
Let $N$ be a prime number and  $ \chi$ an even, non-principal  Dirichlet character modulo $N$. For any  Dirichlet character $\eta$ of conductor coprime to $N$  we have 
\begin{itemize}
    \item[(i)] $ \Lambda(E_2, \eta,1) = \frac{-1}{2} (1 - \eta(N)) B_{1, \overline{\eta}} B_{1, \eta}$; \\
    \item[(ii)] $ \Lambda(E_2^{\chi}, \eta, 1)= -\frac{1}{2} \frac{g(\overline{\eta})}{g (\overline{\eta \chi})}B_{1, \overline{\eta \chi}}B_{1, \chi}$; \\
    \item[(iii)] $ \Lambda(E_{2, \chi}, \eta, 1) = - \frac{1}{2}B_{1, \overline{\eta}}B_{1, \eta \chi}$.
\end{itemize}
\end{lem}
\begin{proof}
  This follows from the previous \Cref{factorisationoflfns} combined with the fact that $L(0, \eta) = - B_{1, \eta}$, as shown in \cite[page 135]{diamond2005first}, and $ L(1, \eta) = \frac{\pi i }{g(\overline{\eta})}B_{1, \overline{\eta}}$, which follows from the functional equation \cite[page 121]{diamond2005first}.
\end{proof}

We note that when $\eta$ is even, both $B_{1, \chi}$ and $L(1, \chi)$ are trivial, by the functional equation, and hence the special values are zero. We now have all necessary ingredients to compute the periods $\mathcal{P}_{\Gamma_1(N)}(E)$. 
\begin{prop} \label{periodscomps}
Let $N$ be a prime number and $\chi$ an even, non-principal Dirichlet character modulo $N$. Then:
 \begin{itemize}
     \item[(i)] $\mathcal{P}_{\Gamma_1(N)}(E_2) = \Z + \frac{N-1}{24} \Z$;\\
     \item[(ii)] $ \mathcal{P}_{\Gamma_1(N)}(E_{2}^{\chi}) = \frac{g(\chi)}{N} \Z[\chi] + \frac{g(\chi)}{4N}B_{2, \overline{\chi}} \Z[\chi]$;\\
     \item[(iii)] $ \mathcal{P}_{\Gamma_1(N)}(E_{2, \chi}) = \Z [\chi] + \frac{B_{2, \chi}}{4} \Z [\chi]$. 
 \end{itemize}
\end{prop}
\begin{proof}
To apply Proposition \ref{prop:stevensperiods}, we take 
$$S = \{ p : p \ \text{prime},\  p \equiv -1 \mod{4N} \}$$
and we write $\mathfrak{X}_S$ for the set of primitive, non-quadratic Dirichlet characters whose conductor is a prime number in $S$. 

Stevens determines $\mathcal{P}_{\Gamma_1(N)}(E_2)$ in \cite[Example 4.4]{stevens1985cuspidal}. For $E_{2, \chi}$ and $E_{2}^{\chi}$ similar calculations can be found in \cite[Theorem 3.6.1]{stevens2012arithmetic}. 
We review these straightforward calculations for completeness.

For any $\eta \in \mathfrak{X}_S$ we have 
 $$ \Lambda_{\pm} (E_2, \eta, 1) = \begin{cases}
           \frac{1}{4} (1 - \eta(N))B_{1, \eta}B_{1, \overline{\eta}} \ \text{if} \ \eta \ \text{ is odd};\\
          \pm  \frac{1}{4} (1 -  \left( \frac{N}{m} \right)\eta(N))B_{1, \eta \chi_m}B_{1, \overline{\eta \chi_m}} \ \text{if} \ \eta \ \text{ is even},
        \end{cases}$$

 where $m$ is the conductor of $\eta$. By \Cref{bernoullifacts}(ii), it follows that 
 $$ \Lambda_{\pm} (E_2, \eta, 1) \in \Z  \left[ \eta, \frac{1}{m} \right] = \Z \left[ \overline{\eta}, \frac{1}{m} \right]$$
 and thus by \Cref{prop:stevensperiods}
 $$ \mathcal{P}_{\Gamma_1(N)}(E_2) \subseteq \Z + \mathcal{R}_{\Gamma_1(N)}(E_2) = \Z + \frac{N-1}{24} \Z.$$
 The reverse inclusion follows from the fact that for any prime $\mathfrak{p} \subset \Bar{\Q}$, by \Cref{bernoullifacts} there exist infinitely many $\eta \in \mathfrak{X}_S$ such that $ \Lambda_{\pm }(E_2, \eta, 1)$ is a $\mathfrak{p}$-unit. 
 
For $E = E_2^{\chi}$, we have 
 
$$  \Lambda_{\pm} (E_2^{\chi}, \eta, 1) = \begin{cases}
           - \frac{1}{4}  \frac{g(\overline{\eta})}{g(\overline{\chi \eta)}}B_{1, \eta}B_{1, \overline{ \chi \eta}} \ \text{if} \ \eta \ \text{ is odd};\\
           \mp \frac{1}{4}  \frac{g(\overline{\eta \chi_m})}{g(\overline{\chi \eta \chi_m)}}B_{1, \eta}B_{1, \ \eta \chi_m} \ \text{if} \ \eta \ \text{ is even}.
        \end{cases}$$ 
For two Dirichlet characters $\alpha, \beta$ of co-prime conductors $A,B$ we have 
$$ g(\alpha \cdot \beta) = \alpha(B) \beta(A) g(\alpha) g(\beta)$$
and applying this to $\Lambda_{\pm}(E_2^{\chi}, \eta, 1)$ we obtain 
$$  \Lambda_{\pm} (E_2^{\chi}, \eta, 1) = \begin{cases}
           - \frac{1}{4}  \frac{g(\overline{\eta})}{g(\overline{\chi \eta)}}B_{1, \eta}B_{1, \overline{ \chi \eta}} \ \text{if} \ \eta \ \text{ is odd};\\
           \mp \frac{1}{4}  \frac{g(\overline{\eta \chi_m})}{g(\overline{\chi \eta \chi_m)}}B_{1, \eta}B_{1, \ \eta \chi_m} \ \text{if} \ \eta \ \text{ is even}.
        \end{cases}.$$ 
By \Cref{bernoullifacts} it follows that
$$\Lambda_{\pm}(E_2^\chi, \eta, 1) \in \frac{g(\chi)}{N} \Z \left[ \chi, \eta, \frac{1}{m} \right].$$
and hence by \Cref{prop:stevensperiods}
$$\mathcal{P}_{\Gamma_1(N)} (E_2^{\chi}) \subseteq \frac{g(\chi)}{N} \Z [ \chi] + \mathcal{R}_{\Gamma_1(N)}(E_2^\chi).$$
The reverse inclusion follows from the same argument as before, namely, for any prime $\mathfrak{p} \subseteq \Bar{\Q}$ there exists infinitely many $\eta \in \mathfrak{X}_S$ such that $\Lambda_{\pm}  (E_2^{\chi}, \eta, 1)$ is a $\mathfrak{p}$-unit. 

Finally, for $E_{2, \chi}$ and any $\eta \in \mathfrak{X}_S$ we have

$$  \Lambda_{\pm} (E_{2,\chi}, \eta, 1) = \begin{cases}
           \frac{1}{4} B_{1, \overline{\eta}}B_{1, \overline{ \chi \eta}} \ \text{if} \ \eta \ \text{ is odd};\\
           \pm \frac{1}{4} B_{1, \overline{\eta} \overline{\chi_p}}B_{1, \ \overline{\eta \chi_p \chi}} \ \text{if} \ \eta \ \text{ is even}.
        \end{cases}$$ 
Proceeding as in the previous case, we have 
$$\mathcal{P}_{\Gamma_1(N)} (E_{2, \chi}) \subseteq \Z [ \chi] + \mathcal{R}_{\Gamma_1(N)}(E_{2,\chi}).$$
and applying \Cref{bernoullifacts}, we conclude that the above is in fact an equality. 
\end{proof}
\begin{thm} \label{Gamma1cuspidalgroups}
Let $N \ge 13$ be a prime number and $\chi  \in \Hat{G}$. Then 
    \begin{itemize}
        \item[(i)] $ \mathcal{C}_{\Gamma_1(N)}(E_2) \cong \Z / n_N \Z$ where $n_N := \frac{N-1}{\gcd(N-1, 24)}$;\\
        \item[(ii)] $ \mathcal{C}_{\Gamma_1(N)}(E_2^{\chi}) \cong \Z[\bar{\chi}]/ n_{\bar{\chi}}$ where $n_{\bar{\chi}} := \Z [\bar{\chi}] \cap \frac{B_{2, \bar{\chi}}}{4} \Z[\bar{\chi}]$;\\
     \item[(iii)] $ \mathcal{C}_{\Gamma_1(N)}(E_{2,\chi}) \cong \Z[\chi]/ n_{\chi}$ where $n_{\chi} := \Z [\chi] \cap \frac{B_{2, \chi}}{4} \Z[\chi]$.
    \end{itemize}
\end{thm}

\begin{proof}
 This follows from \Cref{prop: duality}, \Cref{residuescomps} and \Cref{periodscomps}.
\end{proof}

\subsection{The cuspidal groups $\mathcal{C}_{\Gamma_H(N)}(E)$}
The periods over $\Gamma_H(N)$ cannot be computed in the same manner, since Stevens uses the fact that $\Gamma_1(N)$ can be generated using $\Gamma(N)$ and a parabolic element. Instead, for any $E \in \mathcal{E}_2(\Gamma_H(N))$ we compute $\mathcal{C}_{\Gamma_1(N)}(E)$ and note the following. The quotient map $\pi : X_\mu(N) \rightarrow X_H(N)$ induces a pushforward and a pullback map between Jacobians, 
$$ \pi_* : J_1(N) \rightarrow J_H(N) \ \text{and} \ \pi^* : J_H(N) \rightarrow J_1(N).$$
The pullback map induces the following short exact sequence
$$ 0 \rightarrow \ker(\pi^*) \cap \mathcal{C}_{\Gamma_H(N)}(E) \rightarrow \mathcal{C}_{\Gamma_H(N)}(E) \rightarrow \mathcal{C}_{\Gamma_1(N)}(E).$$

For any  $x \in \ker(\pi^*)$, we have 
$$ dx = \pi_* \pi^* (x) = \pi_*(0) =0$$
where $d = \vert H \vert$. If the order of $x$ is coprime to $d$, we can invert $d$, and this gives us the following 
\begin{equation}
\mathcal{C}_{\Gamma_H(N)}(E)[p^\infty] \cong \mathcal{C}_{\Gamma_1(N)}(E)[p^\infty]
\end{equation}
for all primes $\ell \nmid \vert H \vert$.

Our proof will only use the order $\vert \mathcal{C}_{\Gamma_H(N)}(E) \vert$, for which we give a lower bound. 

\begin{thm} \label{GammaHcuspidalgroups}
Let $N \ge 5$ be a prime number, $H$ a subgroup of $G$. Then, for any $E \in \mathcal{E}_2(\Gamma_H(N))$ we have
\begin{equation}
 \vert \mathcal{C}_{\Gamma_H(N)}(E) \vert \ge \vert \mathcal{C}_{\Gamma_1(N)}(E) \vert.    
\end{equation}
\end{thm}
\begin{proof}
The differential defined by $E$ on $X_\mu(N)$ is the pullback via $\pi$ of the differential defined by $E$ on $X_H(N)$. The map $\pi$ is unramified at cusps, and hence
$$\delta_{\Gamma_1(N)}(E) = \pi^* \delta_{\Gamma_H(N)}(E) $$
where $\delta_\Gamma(E)$ is the residual divisor of $E$ on $X_\Gamma$. 
Recall that  $\mathcal{R}_{\Gamma_H(N)}(E) =  \mathcal{R}_{\Gamma_1(N)}(E)$, and hence it follows from the definition of $\mathcal{C}_\Gamma(E)$ that $\pi^*$ induces a surjection 
$$ \mathcal{C}_{\Gamma_H(N)}(E) \rightarrow \mathcal{C}_{\Gamma_1(N)}(E)$$
which proves our claim. 
\end{proof}

\section{Eisenstein ideals} \label{eisensteinidealssec}
Throughout this section, we take $E$ to be $E_{2, \chi}$ or $E_2^\chi$ for some non-trivial $\chi \in \hat{G}_H$. The \textit{Eisenstein ideal of $E$} is the annihilating ideal 
$$\mathcal{I}(E) = \Ann(E) \subseteq \mathbb{T}_m \otimes \Z [\chi].$$
We denote by $\mathrm{I}(E)$ the image of $\mathcal{I}(E) $ in $\mathbb{T}_s \otimes \Z[\chi]$, which we naturally identify with $\mathbb{T} \otimes \Z[\chi]$, where $\mathbb{T}$ is the Hecke algebra acting on the Jacobian.

In this section, we show that $\mathrm{I}(E)$ is of finite index, and we compute this index and compare it to the order of the cuspidal group $\mathcal{C}_{\Gamma_H(N)}^w(E)$, the image of . $\mathcal{C}_{\Gamma_H(N)}(E)$ under the Atkin-Lehner involution.

\begin{remark}
  One can make the same definition of the Eisenstein ideal for $E = E_2$ (and $\chi =1$). The computation of the index is essentially the same as that of Mazur's Eisenstein ideal \cite[Proposition 9.7]{mazur1977modular}. We will not use this in our proofs, and hence we choose to omit it.   
\end{remark}

\subsection{Hecke Action and Generators of Eisenstein Ideals}
We begin by recalling the action of Hecke operators on the standard basis of $\mathcal{E}_2(\Gamma_H(N))$ given in the \S\ref{eisensteinseriessec}.

\begin{lem} Let $\chi \in \hat{G}_H$, $\chi \ne 1$ and $d \in G_H$. Then 
\begin{itemize}
    \item[(i)] $ \langle d \rangle E_2 = E_2$;\\
    \item[(ii)] $ \langle d\rangle E_{2, \chi} = \chi(d) E_{2, \chi}$;\\
    \item[(iii)] $ \langle d \rangle E_{2}^\chi = \chi(d) E_{2}^\chi$.
\end{itemize}
    \end{lem}
    \begin{proof}
     The first claim follows from the fact that $E_2 \in \mathcal{E}_2(\Gamma_0(N))$ and $\mathcal{M}_2(\Gamma_0(N))$ is invariant under the action of diamond operators. Parts (ii) and (iii) follow from the fact that $E_{2, \chi}$ and $E_2^\chi$ are Hecke eigenforms with Nebentypus $\chi$ \cite[Section 5.9]{diamond2005first}. 
    \end{proof}

\begin{lem}
 Let $\chi \in \hat{G}_H$, $\chi \ne 1$ and $p$ a prime number. Then 
 \begin{itemize}
     \item[(i)] $T_p E_2 =  ( \displaystyle \sum_{0< t \mid p,  N \nmid t} t )E_2$; \\
     \item[(ii)] $T_pE_{2, \chi} = ( \displaystyle \sum_{0 < t \mid p} \chi(t) t) E_{2, \chi}$;\\ 
          \item[(iii)] $T_pE_{2}^{\chi} = ( \displaystyle \sum_{0 < t \mid p} \chi \left( \frac{p}{t} \right) t) E_{2}^{\chi}$.
 \end{itemize}
\end{lem}
\begin{proof}
 This is determined in \cite[Section 5.9]{diamond2005first}  
\end{proof}
 From these we easily deduce generators of our Eisenstein ideals.
A straightforward consequence of these lemmata is an explicit set of generators of our Eisenstein ideals. 
 \begin{cor} \label{eisensteinideals}
  Let $\chi \in \hat{G}_H$, $ \chi \ne 1 $. Then we have
  \begin{itemize}
      \item[(i)] $\mathrm{I}(E_{2, \chi}) = \langle T_N -1 , T_\ell - 1 -  \chi (\ell ) \ell, \langle d \rangle -  \chi (d)  \ \vert  \ \ell \ne N \ \text{primes}, d \in G_H  \rangle \subseteq \mathbb{T} \otimes \Z [ \chi ] $; \\ 
      \item[(ii)] $\mathrm{I}(E_{2}^{\chi}) = \langle T_N -N , T_\ell - \chi (\ell ) -  \ell, \langle d \rangle -  \chi (d)  \ \vert \  \ell \ne N \ \text{primes}, d \in G_H  \rangle \subseteq \mathbb{T} \otimes \Z [ \chi]$.
  \end{itemize}
 \end{cor}
\subsection{Cuspidal Annihilators} We write $\mathcal{C}_{\Gamma_H(N)}^w(E)$ for the group $w (\mathcal{C}_{\Gamma_H(N)}(E))$, where $w$ is the Fricke involution defined in \S \ref{2.3}. As $w$ is an automorphism of $X_H(N)$, we have  
\begin{equation}
 \mathcal{C}_{\Gamma_H(N)}^w(E) \cong     \mathcal{C}_{\Gamma_H(N)}(E)
\end{equation}
where the isomorphism is induced by the Fricke involution. 

From the definition of cuspidal groups and \Cref{residuescomps} that $\mathcal{C}_{\Gamma_H(N)}^w(E_{2, \chi})$ consists of divisors of the form 
\begin{equation}
    \displaystyle \sum_{a \in G_H} \phi(\bar{\chi}(a)) Q_a \ \ \phi \in \Hom( \Z[\chi], \Z) 
\end{equation}
and $\mathcal{C}_{\Gamma_H(N)}^w(E_{2}^{\chi})$ consists of divisors of the form 
\begin{equation}
  \displaystyle \sum_{a \in G_H} \phi(\chi(a)) P_a \ \ \phi \in \Hom( \Z[\chi], \Z)   
\end{equation}
where the cusps $P_a$ and $Q_a$ are as defined in \S\ref{2.4}, and the sums over $G_H$ are  to be interpreted as over a set of integer representatives of $G_H$.

\begin{prop} \label{cuspidalgpsmods}
The cuspidal group $\mathcal{C}_{\Gamma_H(N)}^w(E)$ is a $\Z[\chi]$-module, with the action of $\chi$ being through the Diamond operators. More precisely, for any $d \in G_H$, 
\begin{equation}
  \chi(d) \cdot D  = \langle d \rangle D   
\end{equation}
for all $D \in \mathcal{C}_{\Gamma_H(N)}^w(E)$.  
\end{prop}
\begin{proof}
We define a $\Z[\chi]$-module structure on $\Hom( \Z[\chi], \Z) $ by 
$$ \left( a \cdot \phi \right) (x) := \phi(a x) $$
for all $a,x \in \Z[\chi]$ and $\phi \in \Hom( \Z[\chi], \Z) $. If $E = E_{2, \chi}$, from the explicit action of Diamond operators on $Q_a$ described in \S \ref{2.4} we get 
\begin{align*}
\langle d \rangle \displaystyle \left( \sum_{a \in G_H}  \phi(\bar{\chi}(a)) Q_a \right) & =  \displaystyle  \sum_{a \in G_H}  \phi(\bar{\chi}(a)) Q_{da} \\ 
 & =  \displaystyle  \sum_{a \in G_H}  \phi(\bar{\chi}(a) \bar{\chi}(d^{-1})) Q_{a} \\ 
    & =  \displaystyle  \sum_{a \in G_H}  \chi(d) \phi(\bar{\chi}(a)) Q_{a} \\  
\end{align*}
and this proves our claim for $E_{2, \chi}$.  The argument for $E_2^\chi$ is similar, with $\langle d \rangle P_a = P_{d^{-1}a}$ for all $d,a \in G_H$.
\end{proof}

\begin{cor} \label{annihilatorofcusps}
 The cuspidal group $\mathcal{C}_{\Gamma_H(N)}(E)$ is annihilated by $\mathrm{I}(E)$, as a $\mathbb{T} \otimes \Z[\chi]$ module.    
\end{cor}
\begin{proof}
  For $E = E_{2, \chi}$, by \Cref{cuspidalgpsmods}, we have that $\langle d  \rangle - \chi(d)$ annihilates $\mathcal{C}_{\Gamma_H(N)}(E)$ for all $d \in G_H$. 
  From the explicit description of Hecke operators on cusps given in \S \ref{2.4} we have that 
  $$ T_{\ell} = 1 + \ell \langle \ell \rangle$$
  on $\mathcal{C}_{\Gamma_H(N)}(E)$ for all $d \in G_H$, and hence combining this with \Cref{cuspidalgpsmods} we get that 
  $$T_{\ell} -1  - \ell \chi(\ell) $$
  annihilates the cuspidal group for all $\ell \ne N$. 
The Hecke operator $T_N$ acts as 
$$ T_N \displaystyle \left( \sum_{a \in G_H}  \phi(\bar{\chi}(a)) Q_a \right) =  \displaystyle 
\sum_{a \in G_H}  \phi(\bar{\chi}(a)) Q_a  + \left( \sum_{a \in G_H}  \phi(\bar{\chi}(a))\right) \sum_{a \in G_H}P_a$$
 for all $\phi \in \Hom( \Z[\chi], \Z) $. As $\chi$ is non-trivial, 
 $$ \sum_{a \in G_H}  \phi(\bar{\chi}(a)) =0 $$
 which completes our proof for $E_{2, \chi}$.  The case of $E_{2}^\chi$ is very similar. 
\end{proof}

\subsection{Index Calculations} The arguments of this section are natural extension of Mazur's \cite[Proposition 9.7]{mazur1977modular}. We begin by showing that Eisenstein ideals $\mathrm{I}(E)$ are of finite index. 

\begin{prop} \label{finiteindexprop}
     The quotient $\mathbb{T} \otimes \Z [\chi] / \mathrm{I}(E)$ is a finite ring and cyclic $\Z[\chi]$-module.  
\end{prop}
\begin{proof}
   For both $E = E_{2, \chi}$ and $E_2^\chi$ the arguments are essentially the same. We prove the case of $E = E_{2, \chi}$ only. 
  By definition, any Hecke operator can be represented by an element of $\Z [\chi]$ in  $\mathbb{T}/ \mathrm{I}_s(E_{2, \chi})$, and thus we get a surjection 
$$ \varphi : \Z[\chi] \rightarrow  \mathbb{T}_s/ \mathrm{I}_s(E_{2, \chi}).$$
If this is an isomorphism, it gives rise to a homomorphism 
$$\mathbb{T}_s \rightarrow  \mathbb{T}_s \otimes \Z [\chi]/ I_s(E_{2,\chi}) \cong \Z[\chi] \rightarrow \mathbb{C} $$
for some fixed embedding $\Z[ \chi ] \subset \mathbb{C}$. This homomorphism corresponds to a weight $2$ cusp form $f$ by Hecke-cusp duality (see  \Cref{duality1}). The $q$-expansion of $f$ has coefficients $a_\ell(f) = 1 + \chi(\ell) \ell$ for all prime $\ell \ne N$. By the reverse triangle inequality 
$$ \lvert a_{\ell} \vert \ge \ell -1$$
which contradicts the Ramanujan-Petersson bound \cite{DeligneBound} for $\ell \ge 7$. 
\end{proof}
We write $n(E)$ for the order of $\mathbb{T} \otimes \Z [\chi] / \mathrm{I}(E)$. We compute this index directly.  The following result is crucial in our calculations.

\begin{lem}{(Reduction of Level)} \label{reduction of level}
Let $R$ be a $\Z[\frac{1}{N} ]$ algebra. If the $q$-expansion of $f \in M_2(\Gamma_H(N), R)$ is a power series in $q^N$, then there exists a modular form  $g \in M_2(\SL_2(\Z), R)$ such that $f(q) = g(q^N)$.   
\end{lem}
\begin{proof}
This is proved for $\Gamma_1(N)$ in \cite[Lemma 1.3.4]{ohta2013eisenstein}, and the claim follows for level $\Gamma_H(N)$ by the definition of these spaces. 
 \end{proof}

\begin{thm} \label{indexcalcthm}
Let $\chi \in \Hat{G}_H$ be non-trivial, and $E = E_{2, \chi}$ or $E_2^\chi$. Then, for any prime  $p \nmid $, $v_p(n(E)) = v_p (\vert \mathcal{C}_{\Gamma_H(N)}(E) \vert )$. 
\end{thm}
\begin{proof}
By \Cref{annihilatorofcusps}, $\mathcal{C}^w_{\Gamma_H(N)}(E)$ is a cyclic $\mathbb{T} \otimes \Z[\chi]/I(E)$-module and thus 
$$ v_p \left( \vert  \mathcal{C}_{\Gamma_H(N)}^w(E)  \vert  \right) 
\le v_p \left( \vert \mathbb{T} \otimes \Z[\chi]/I(E)  \vert  \right) = v_p (n(E)) $$
for any prime $p$.

For the upper bound, we first consider $E = E_{2, \chi}$. Recall from the proof of \Cref{finiteindexprop} that 
$$ \mathbb{T}_s \otimes \Z [\chi]/ \mathrm{I}(E_{2, \chi}) \cong \Z [\chi]/ \ker (\varphi_{E_{2, \chi}}) $$
where $\varphi_{E_{2, \chi}}$ is the map
$$\varphi_{E_{2, \chi}} : \Z { \chi } \rightarrow \mathbb{T}_s \otimes \Z [\chi]/ \mathrm{I}(E_{2, \chi}).$$
For any primes $p$, consider the homomorphism 
$$ \mathbb{T}_s \rightarrow \mathbb{T}_s \otimes  \left( \Z [\chi]/ \mathrm{I}(E_{2, \chi}) \right)[p^\infty] \rightarrow  \left( \Z [\chi]/ \ker (\varphi_{E_{2, \chi}}) \right)[p^\infty].$$
By duality (see \Cref{duality1}), this corresponds to a normalised cusp from $$f \in M_2(\Gamma_H(N), \left( \Z [\chi]/ \ker (\varphi_{E_{2, \chi}}) \right)[p^\infty])$$ with $q$-expansion coefficients 
$$ a_\ell(f) = 1 + \chi(\ell)l$$
for all primes $\ell \ne N$.
Assume $p \ne 6N$. Then, we can view $E_{2, \chi}$ as a modular form in  $M_2(\Gamma_H(N), \left( \Z [\chi]/ \ker (\varphi_{E_{2, \chi}}) \right)[p^\infty])$,  and the difference 
$$E_{2,\chi} -f \in M_2(\Gamma_H(N), \left( \Z [\chi]/ \ker (\varphi_{E_{2, \chi}}) \right)[p^\infty])$$
has $q$-expansion 
$$ (E_{2, \chi} -f)(q) = \displaystyle \sum_{n\ge 0} a_n q^{nN}.$$
 
  As $p \ne N$, by \Cref{reduction of level}, there exists a weight $2$ modular form $g$ of level $\SL_2(\Z)$ such that 
$$ (E_{2,\chi} - f)(q) = g(q^N).$$
As  $p \nmid 6$,  $g$ is necessarily zero by \cite{katz2021question}, \cite[Appendix 1.2]{katz1973p}\footnote{Katz shows that the graded ring of modular forms of level $\SL_2(\Z)$ over $R$ is generated by a form of weight $4$ and one of weight $6$.}. It follows that  $E_{2,\chi}$ is a cusp form when viewed as a modular form in  $M_2(\Gamma_H(N), \left( \Z [\chi]/ \ker (\varphi_{E_{2, \chi}}) \right)[p^\infty])$ , and necessarily all constant terms of $E_{2, \chi}$ are in $\ker( \varphi_{E_{2, \chi}})$, and hence  
$$ n_\chi := \frac{B_{2, \chi}}{4} \Z[\chi] \cap \Z[\chi] \subseteq \ker( \varphi_{E_{2, \chi}}).$$
Therefore, for all $p \nmid 6N$ we have 
$$ v_p (n(E)) = v_p( \Z[\chi]/\ker( \varphi_{E_{2, \chi}})) \le v_p( \Z[\chi]/n_\chi)$$
and our results follows since by \Cref{Gamma1cuspidalgroups}, 
$$v_p( \Z[\chi]/n_\chi) =  v_p (\mathcal{C}_{\Gamma_1(N)}(E_{2, \chi}) $$
and by \Cref{GammaHcuspidalgroups} we have 
$$  v_p (\mathcal{C}_{\Gamma_1(N)}(E_{2, \chi})) \le  v_p (\mathcal{C}_{\Gamma_H(N)}(E_{2, \chi}))  =   v_p (\mathcal{C}_{\Gamma_H(N)}^w(E_{2, \chi})). $$
The argument for $E_2^\chi$ is similar. 
\end{proof}

We end this section  by showing that $\mathrm{I}(E) \otimes \Z_p$ can be generated without $T_N$ for all primes $p \nmid 6N$. We write $\mathrm{I}_N(E)$ for the ideal of $\mathbb{T}_s \otimes Z[\chi]$ generated without $T_N -1$ if $E = E_{2, \chi}$, and without $T_N -N$ if $E_2^\chi$. 
\begin{lem} \label{noTN}
 Let $p \nmid 6N$ be prime. Then $\mathrm{I}(E) \otimes \Z_p = \mathrm{I_N}(E) \otimes \Z_p $.
\end{lem}
\begin{proof}
Let $R$ be the quotient 
$$ R = ((\mathbb{T}_s \otimes \Z[\chi])/\mathrm{I}_N(E)) \otimes \Z_p.$$
The canonical map 
$$ \phi : \mathbb{T}_s \rightarrow R $$
corresponds to a normalised cusp form $f \in M_2(\Gamma_H(N); R)$ whose $q$-expansion coefficients
$$ a_n(f) = \phi(T_n).$$
We view $E \in M_2(\Gamma_H(N); R) $, and consider 
$$ f - E \in M_2(\Gamma_H(N); R).$$
Arguing as in \Cref{indexcalcthm}, we get that $f = E $, and in particular, 
$$\phi(T_N) = a_N(f) = a_N(E) $$
that is, $T_N - a_N(E) \in \mathrm{I}_N(E) \otimes \Z_p$ as claimed. 

\end{proof}

\section{Modular representations} \label{repssection}
In this section, we consider the representation attached to a maximal ideal of the Hecke algebra $\mathbb{T}_s$. We study the case where this representation is irreducible, and the consequences of this for the $\mathfrak{m}$-primary torsion of the Jacobian. We give an explicit description of the representation when it is reducible; a description that will be used in the proceeding section. 
\subsection{Modular representations}
Let  $\mathfrak{m}$ be any maximal ideal of $\mathbb{T}_s$ and recall that there exists a Galois representation attached to $\mathfrak{m}$, closely related to the Galois representation attached to a modular form. We briefly review the construction of such representations, by adapting Ribet's argument \cite[Proposition 5.1]{ribetmodular}, which treats the case $\Gamma = \Gamma_0(N)$. As in Ribet's work, this representation is essentially the representation attached to a mod $p$ cusp form  due to Deligne-Serre \cite[Th{\'e}or{\`e}me 6.7]{deligne1974formes}.

\begin{prop} \label{representationconstruction}
Let $ \mathfrak{m}$ be a maximal ideal of $\mathbb{T}$. There exists a unique,  semi-simple representation 
$$ \mathcal{\rho}_{\mathfrak{m}}: \GalQ \rightarrow \GL_2(k_{\mathfrak{m}})$$
which is unramified outside of $N\ell_{\mathfrak{m}}$, and such that
\begin{itemize}
    \item[(i)] $\tr(\mathcal{\rho}_{\mathfrak{m}} (\Frob_p)) = T_p \mod \mathfrak{m},$
    \item[(ii)] $ \det( \mathcal{\rho}_{\mathfrak{m}}(\Frob_p)) = p \langle p \rangle \mod{\mathfrak{m}},$
\end{itemize}
 for all primes $p \nmid N \ell_{\mathfrak{m}}$.
\end{prop}

\begin{proof} The canonical map 
\begin{equation}
    \mathbb{T}_s \rightarrow \mathbb{T}_s/\mathfrak{m},\ \  T \mapsto T \mod{\mathfrak{m}}
\end{equation}
corresponds to a normalised cusp form $f_\mathfrak{m} \in S_2(\Gamma_H(N), k_\mathfrak{m}$ with $q$-expansion  
 \begin{equation} \label{qexp}
     f_{\mathfrak{m}}(q) = \displaystyle \sum_{n \ge 1} t_n q^n \ \text{where} \ t_n \equiv T_n \mod{ \mathfrak{m}}.
 \end{equation}
The form  $f_{\mathfrak{m}}$ is an eigenform mod $\mathfrak{m}$ (in the sense of Deligne-Serre \cite[Section 6]{deligne1974formes}) for all $T_n$, $n \ge 1$, with eigenvalues $t_n$. Moreover, $f_\mathfrak{m}$ is a cusp form  mod $\mathfrak{m}$. To see this, we use  Ribet's argument \cite[Proposition 5.1]{ribetmodular}, adapted to this setting. 

We choose a number field $K$ and a prime $\lambda \vert \ell_{\mathfrak{m}}$ of $K$ such that the residue field at $\lambda$, $k_\lambda$, contains a subfield isomorphic to $k_{\mathfrak{m}}$. We view $f_{\mathfrak{m}} \in S_2(\Gamma, k_{\lambda}) := S_2(\Gamma, \Z) \otimes k_{\lambda}$ and lift it to an element of $\Tilde{f} \in S_2(\Gamma, \mathcal{O}_\lambda) := S_2(\Gamma, \Z) \otimes \mathcal{O}_\lambda$, where $\mathcal{O}_\lambda$ is the valuation ring at $\lambda$. Then $\Tilde{f}$ is a cusp form, whose $q$-expansion has coefficients in $\mathcal{O}_\lambda$, and the reduction of this $q$-expansion coincides with \eqref{qexp}. We take $\rho_{\mathfrak{m}}$ to be the representation attached to $(f, \lambda)$ constructed in \cite[Th{\'e}or{\`e}me 6.7]{deligne1974formes}, that is, 
\begin{equation} \label{formrep}
    \rho_{\mathfrak{m}} \simeq \bar{\rho}_{f,\lambda}^{ss}
\end{equation}
 where $\rho_{f,\lambda}$ is the $\ell$-adic representation attached to $(f,\lambda)$.

 This is independent of the choice of $K$ and $f$, since a representation is determined by the characteristic polynomials of Frobenius ( by the Brauer-Nesbitt theorem \cite[Proposition 30.16]{curtis1966representation}) and these are determined by the reduction of $q$-expansion, which coincide for all choices  ($f$, $\lambda$) by construction. 
\end{proof}

\begin{cor} \label{cor: det}
Let $\mathfrak{m} \subset \mathbb{T}$ be a maximal ideal. Then 
$$\det( \rho_{\mathfrak{m}}) = \epsilon_{\mathfrak{m}} \chi_{\ell_{\mathfrak{m}}} $$
where $\epsilon_{\mathfrak{m}}$ is the reduction mod $\mathfrak{m}$ of a character in $\Hat{G}_H$ and $\chi_{\ell_{\mathfrak{m}}}$ is the $\mod{\ell_{\mathfrak{m}}}$ cyclotomic character. 
\end{cor}
\begin{proof}
By construction, $\rho_\mathfrak{m} \cong \bar{\rho}_{f,\lambda}^{ss}$, where $f$ is a modular form with Nebentypus $\epsilon$. Taking $\epsilon_{\mathfrak{m}}$ to be the reduction of this, the claim follows from \cite[Th{\'e}or{\`e}me 6.7]{deligne1974formes} and the Chebotarev density theorem.
\end{proof}

\begin{defn}
 We call $\epsilon_\mathfrak{m}$ as above the \textit{Nebentypus} of $\mathfrak{m}. $   
\end{defn}

\begin{defn}
A maximal ideal $\mathfrak{m}$ of $\mathbb{T}$ is an \textbf{Eisenstein maximal ideal} if the representation $\rho_{\mathfrak{m}}$ is reducible, and it is a \textbf{non-Eisenstein maximal ideal} if $\rho_{\mathfrak{m}}$ is irreducible.    \end{defn}

We now define a second Galois representation attached to $\mathfrak{m}$. We view $\mathfrak{m}$ as a maximal ideal of $\mathbf{T}$, the Hecke algebra acting on the Jacobian $J_H(N)$, and consider the kernel 
$$ J[\mathfrak{m}] := \{ P \in J_{H}(N)(\Bar{\Q}) \ \vert \ \sigma (P) =0 \ \text{for all} \ \sigma \in \mathfrak{m} \}. $$
There are natural actions of $\GalQ$ and $k_{\mathfrak{m}} \cong \mathbf{T}/ \mathfrak{m}$ on this space, and we obtain a continuous representation 
\begin{equation}
    \rho(\mathfrak{m}) : \GalQ \rightarrow \End(J_H(N) [\mathfrak{m}] ).
\end{equation}

We write $J (\mathfrak{m})$ for the  $\mathfrak{m}$-primary torsion  of $J_H(N)$, that is, 
 $$J (\mathfrak{m}) = \displaystyle \bigcup_{n \ge 1 } J[\mathfrak{m}^n].$$
In what follows, we use the representations $\mathcal{\rho}_\mathfrak{m}$ and $\rho(\mathfrak{m})$ to understand the $\mathfrak{m}$-primary torsion over the field of definition of the cusps. 

\subsection{Non-Eisenstein Maximal Ideals}

\begin{lem} \label{lem: absirr}
Suppose  $\mathfrak{m} \subset \mathbb{T}$ is a non-Eisenstein maximal ideal and $\ell_{\mathfrak{m}}$ is odd. Then $\mathcal{\rho}_{\mathfrak{m}}$ is absolutely irreducible\footnote{By absolutely irreducible, we mean that $\rho_{\mathfrak{m}} \otimes \bar{k}_{\mathfrak{m}}$ is irreducible.}. 
\end{lem}

\begin{proof}Assume $\rho_{\mathfrak{m}}$ is absolutely reducible. Then 
$$ \rho_{\mathfrak{m}} \otimes \Bar{k}_{\mathfrak{m}}^\times  \isom \chi_1 \oplus \chi_2
$$
with characters $\chi_i : \GalQ \rightarrow \overline{k}_\mathfrak{m}^\times$. As $\{ \chi_1, \chi_2\}$ are stable under $\GalQ$, it follows that 
$$ \rho_{\mathfrak{m}} \otimes k^\times  \isom \chi \oplus \chi^{\sigma}
$$
where $k$ is a quadratic extension of $k(\mathfrak{m})$, $\chi: \GalQ \rightarrow k^{\times}$ is a character, and $ \chi^{\sigma}$ its quadratic conjugate. Let $\tau \in \GalQ$ be the automorphism induced by complex conjugation. Then, by construction 
$$\det (\rho_{\mathfrak{m}}(c)) = \chi(c) \chi^{\sigma}(c) = \chi(c)^2 =1.$$

By Corollary \ref{cor: det}
$$ \det(\rho_{\mathfrak{m}}) = \epsilon \cdot \chi_{\ell_{\mathfrak{m}}} $$
where $\epsilon$ the reduction of an even Dirichlet character modulo $N$ and $\chi_{\ell_{\mathfrak{m}}}$ is the cyclotomic character modulo $\ell_{\mathfrak{m}}$. In particular, $ \det(\rho_{\mathfrak{m}}) = -1$, and this is a contradiction, since $\ell_{\mathfrak{m}}$ is odd.  
  \end{proof}

\begin{lem} \label{lem : 2reps}
  Suppose $\mathfrak{m} \subset \mathbb{T}$ is a non-Eisenstein maximal ideal and $\ell_{\mathfrak{m}}$ is odd. Then, any irreducible sub-representation of $\rho(\mathfrak{m})$ is isomorphic to  $\rho_{\mathfrak{m}}$.  
\end{lem}

\begin{proof}
Let $\rho$ be any irreducible sub-representation of $\rho (\mathfrak{m})$ over $k_{\mathfrak{m}}$. By the Eichler-Shimura relation 
$$ \text{Tr}(\rho(\Frob_p)) \equiv T_p \mod{\mathfrak{m}} \ \text{and} \ \det(\rho(\Frob_p)) = p \langle p \rangle \mod{\mathfrak{m}} $$ 
for all $p \nmid N\ell_{\mathfrak{m}}$. Hence, by Chebotarev density and the Brauer-Nesbitt theorem $\rho \simeq \rho_{\mathfrak{m}}^{ss}$, and our claim follows since by \Cref{lem: absirr}, $\rho_{\mathfrak{m}}^{ss} = \rho_{\mathfrak{m}}$. 
\end{proof}

For any extension $F/\Q$ and any ideal $\mathfrak{m} \subseteq \mathbb{T}$ and integer $n \ge 1$, we write 
$$ J(F)[\mathfrak{m}^n] := \{ P \in J_H(N)(F) \ \vert \ \sigma P =0 \ \text{for all} \ \sigma \in \mathfrak{m}^n \}$$ 
and we write 
$$J(F)(\mathfrak{m}) = \displaystyle \bigcup_{n \ge 1} J(F)[\mathfrak{m}^n]$$
for the \textbf{$\mathfrak{m}$-primary torsion} of $J_H(N)$ defined over $F$. 
\begin{prop} \label{prop: zero kernel}
 Let $F/\mathbb{Q}$ be an abelian extension and $\mathfrak{m} \subseteq \mathbb{T}$ a maximal non-Eisenstein ideal with $\ell_{\mathfrak{m}}$ odd. Then $J(F)[\mathfrak{m}] =0$.   
\end{prop}
\begin{proof}
Suppose $P \in  J_H(N)(F)[\mathfrak{m}]$. The action of $\GalQ$ factors through $\Gal(K/Q)$, and this can be diagonalised to act on the line $\{ k \cdot P \ \vert \ k \in \Z \}$. If $P \ne 0$, this defines a $1$-dimensional sub-representation of $\rho(\mathfrak{m})$. By Lemma \ref{lem : 2reps}, all sub-representations of $\rho(\mathfrak{m})$ are two dimensional, and hence $P=0$. 
\end{proof}

\begin{cor} \label{noneisenstein}
  Let $F/\mathbb{Q}$ be an abelian extension and $\mathfrak{m} \subseteq \mathbb{T}$ a maximal non-Eisenstein ideal with $\ell_{\mathfrak{m}}$ odd. Then $J(F)(\mathfrak{m}) =0$.    
\end{cor}
\begin{proof}
Let $P \in  J(F)(\mathfrak{m})$  and let $n \ge 1$ be the minimal integer with $P \in J(F)[\mathfrak{m}^n]$. If $n=1$, then $P=0$ by the previous results. Otherwise, if $P \ne 0$, there exists $T \in \mathfrak{m}^{n-1}$ such that $Q = TP \ne 0$. It follows that $Q \in J(F)[\mathfrak{m}]$, which contracts \Cref{prop: zero kernel}, hence $P=0$. 
\end{proof}

In particular, the field of definition of the cusps is contained in $\Q(\zeta_N)$, and hence it is an abelian extension of the rationals. 

\subsection{Eisenstein Maximal Ideals}
In this section, we describe $\rho_{\mathfrak{m}}$ when $\mathfrak{m}$ is Eisenstein and the residue characteristic is co-prime to $2N$. 
\begin{prop} \label{eisensteinrepresentation}
    Let $\mathfrak{m} \subseteq \mathbb{T}_s$ be an Eisenstein maximal ideal and $\ell_{\mathfrak{m}} \nmid 2N$. Then 
    $$ \rho_\mathfrak{m} \simeq \epsilon_{\mathfrak{m}} \oplus \chi_{\ell_{\mathfrak{m}}} \ \text{or} \ \rho_\mathfrak{m} \simeq 1 \oplus \epsilon_{\mathfrak{m}} \chi_{\ell_{\mathfrak{m}}}  $$
    where $\epsilon_{\mathfrak{m}}$ is the Nebentypus of $\mathfrak{m}$ and $\chi_{\ell_\mathfrak{m}}$ is the mod $\ell_{\mathfrak{m}}$ cyclotomic character. 
\end{prop}
\begin{proof}
  The representation $\rho_{\mathfrak{m}}$ is semi-simple and reducible, and so 
\begin{equation} \label{repdecomp}
  \rho_{\mathfrak{m}} = \chi_1 \oplus \chi_2  
\end{equation}
for two characters $\chi_i : \GalQ \rightarrow k_{\mathfrak{m}}^\times$. By \cite[Proposition 21.6.3]{ribet2011lectures} there exist integers $n_i \ge 1$ and characters $\theta_i : \GalQ \rightarrow k_{\mathfrak{m}}^\times$ unramified at $\ell_{\mathfrak{m}}$ such that $\chi_i = \theta_i \chi_{\ell_{\mathfrak{m}}}^{n_i}$ for $i = 1,2$.  By \Cref{cor: det}, it follows that 
$$ \epsilon_\mathfrak{m} \chi_{\ell_{\mathfrak{m}}} = \theta_1 \theta_2 \chi_{\ell_\mathfrak{m}}^{n_1 + n_2}. $$
As $\ell_{\mathfrak{m}} \ne N$ and the characters $\theta_i$ are unramified at $\ell_{\mathfrak{m}}$, it follows that $\theta_1 \theta_2 = \epsilon_{\mathfrak{m}}$ and $n_1 + n_2 \equiv 1 \mod{(\ell_{\mathfrak{m}} -1)}$.  Moreover, recall that by \eqref{formrep}
$$ \rho_\mathfrak{m} \simeq \overline{\rho_{f, \lambda}}^{ss}$$
for some cusp form of level $\Gamma$. Then the conductor, $\mathrm{cond}(\rho_{\mathfrak{m}}) \mid N$ by \cite[Theorem 4.6]{deligne1974formes}, and since Artin conductor exponents are additive, either $ \mathrm{cond}(\chi_1) = \mathrm{cond}(\chi_2) =1$ or  $\{ \mathrm{cond}( \chi_1), \mathrm{cond}(\chi_2) \} = \{ 1, N \}$.  In the former case, it follows that $\theta_i$ are unramified everywhere and hence trivial, and therefore $$\rho_\mathfrak{m} \simeq \chi_{\ell_{\mathfrak{m}}}^{n_1} \oplus \chi_{\ell_\mathfrak{m}}^{n_2}.$$ 

In the latter case, assume that $\mathrm{cond}(\chi_1) = 1$, and note that by the same argument as above, necessarily $\theta_1 =1$, and since $\theta_1 \theta_2 =  \theta_2 = \epsilon_{\mathfrak{m}}$, it follows that 
$$ \rho_{\mathfrak{m}} \simeq \chi_{\ell_{\mathfrak{m}}}^{n_1} \oplus \epsilon_{\mathfrak{m}} \chi_{\ell_{\mathfrak{m}}}^{n_2}.$$
It remains to show that $\{n_1, n_2\} \equiv \{0, 1\} \mod{(\ell_{\mathfrak{m}} -1)}$.

Let $a_\ell$ be the $T_\ell$ eigenvalue of $f \mod{\mathfrak{m}}$ for some prime $\ell \nmid 2N$. 
By Fontaine's theorem \cite[Theorem 2.6]{edixhoven1992weight}, $a_\ell \ne 0$, and thus by Deligne's theorem \cite[Theorem 2.5]{edixhoven1992weight}
$$ \rho_{\mathfrak{m}}\vert_{G_\ell} \sim \begin{psmallmatrix}
    \lambda(\epsilon(\ell)/a_\ell) \chi & * \\
    0 & \lambda(a_\ell)
\end{psmallmatrix}$$
where $G_\ell$ is the decomposition group at $\ell$ and $\lambda(a) : G_p \rightarrow \bar{\mathbb{F}}_p^*$ is the unramified character which sends $\Frob_p$ to $a$. Our claim follows. 
\end{proof}

\begin{cor}
   Let $\mathfrak{m} \subseteq \mathbb{T}_s$ be an Eisenstein maximal ideal and $\ell_{\mathfrak{m}} \nmid 2N$. If $ \rho_\mathfrak{m} \simeq \alpha_1 \oplus \alpha_2 \chi$, where $(\alpha_1, \alpha_2) = (\epsilon_\mathfrak{m}, 1)$ or $  (1, \epsilon_\mathfrak{m})$ with $\epsilon_\mathfrak{m}$ the Nebentypus of $\mathfrak{m} $ and $\chi$ is the mod $\ell_\mathfrak{m}$ cyclotomic character, then:
   \begin{itemize}
       \item[(i)] $\langle d \rangle \equiv \epsilon_\mathfrak{m}(d) \mod{\mathfrak{m}}$ for all $d \in G_H$;\\
       \item[(ii)] $T_p \equiv \alpha_1(p) + \alpha_2(p) p \mod{\mathfrak{m}}$ for all primes $ p \nmid N \ell_\mathfrak{m}$.
   \end{itemize}
\end{cor}
\begin{proof}
  The first claim follows from the construction of $\rho_\mathfrak{m}$, since $\epsilon_\mathfrak{m}$ is the reduction of the Nebentypus of some $f$ as in \eqref{formrep}. The second claim follows from \Cref{eisensteinrepresentation} and \Cref{representationconstruction}. 
\end{proof}

\section{Eisenstein maximal torsion} \label{s6}
Throughout this section, we take $\mathfrak{m}$ to be a \textbf{Eisenstein maximal ideal} of $\mathbb{T}_s$, or equivalently of $\mathbb{T}$. We write $k_\mathfrak{m}$ for its residue field and $\ell_\mathfrak{m}$ for the residue characteristic. In this section, we show that the $\mathfrak{m}$-primary torsion defined over the field of definition of the cusps is supported on cusps when $\mathfrak{m}$ is Eisenstein and $\ell_\mathfrak{m} \nmid 2kN$. We first establish some notation. 

Let $K_H = (\Q(\zeta_N)^+)^H$ be the field of definition of the cusps of $X_H(N)$. For any $n \ge 1 $, we set
\begin{equation}
     J[\mathfrak{m}^n] := J_H(N)(K_H)[\mathfrak{m}^n] = \{ P \in J_H(N)(K_H) \ \vert \ \sigma P = 0 \ \text{for all} \ \sigma \in \mathfrak{m}^n \}
\end{equation}
and we write 
\begin{equation}
  J_\mathfrak{m} = \displaystyle \cup_{n \ge 1} J[\mathfrak{m}^n]  
\end{equation}
for the $\mathfrak{m}$-primary torsion defined over the field of definition of the cusps. 

Assume $\ell \nmid 2N$. Then,  by \Cref{eisensteinrepresentation} 
\begin{equation}
     \rho_{\mathfrak{m}} \simeq \alpha_1 \oplus \alpha_2 \chi_{\ell_\mathfrak{m}}
\end{equation}
where $\chi_{\ell_\mathfrak{m}} $ is the mod $\ell_\mathfrak{m}$ cyclotomic character and $(\alpha_1, \alpha_2) = (1, \epsilon_\mathfrak{m})$ or $(\epsilon_\mathfrak{m},1)$, where $\epsilon_\mathfrak{m}$ is the Nebentypus of $\mathfrak{m}$. 

Fix embeddings 
$$ \bar{\Q} \hookrightarrow \mathbb{C} \ \text{and} \ \bar{\Q} \hookrightarrow \overline{\Q}_{\ell_\mathfrak{m}}.$$
We further assume that $\ell_\mathfrak{m} \nmid k = \vert G_H \vert$. Let $\chi$ be the unique $\chi \in \hat{G}_H$  whose image in $ \overline{\Q}_{\ell_\mathfrak{m}} $ is the lift of $\epsilon_\mathfrak{m}$. We define the Eisenstein series $E_\mathfrak{m}$ to be 
\begin{equation} 
  E_\mathfrak{m} =  \begin{cases}
       E_2  & \text{if} \  (\alpha_1, \alpha_2) = (1,1); \\
       E_{2, \chi} & \text{if} \ (\alpha_1, \alpha_2) = (1, \epsilon_\mathfrak{m}); \\
        E_{2}^{\chi} & \text{if} \ (\alpha_1, \alpha_2) = (\epsilon_\mathfrak{m}),1; \\
       \end{cases}
\end{equation}
where $E_2, E_{2, \chi}$ and $E_2^\chi$ are as defined in \S \ref{eisensteinseriessec}. The result of this section all impose different conditions on $\ell_\mathfrak{m}$, and we will specify these for each result. 

\subsection{Cyclic Modules} The kernel $J[\mathfrak{m}]$ is a natural $\mathbb{T}/\mathfrak{m}$ module, whilst $J_\mathfrak{m}$ is a module over the localisation $\mathbb{T}_\mathfrak{m}$. In this section, we study the module structures.

\begin{prop} \label{cyclickernel} Suppose $\ell_\mathfrak{m} \nmid 2N$. 
  The kernel $J[\mathfrak{m}]$ is a $\mathbb{T}/\mathfrak{m}$ vector space of dimension at most one. 
\end{prop}
\begin{proof}
 Let $\mathcal{J}$ be the N{\'e}ron model of $J_H(N)$ over $\Z_\ell$, and $\mathcal{J}_s$ its special fibre. We view $J[\mathfrak{m}]$ as a finite {\'e}tale subgroup scheme of $J_H(N)_{/\Z_{\ell}}$, and recall that since $\ell \nmid 2N$, reduction induces an injection 
 $$J[\mathfrak{m}] \hookrightarrow \mathcal{J}_s(\Bar{\mathbb{F}}_\ell)[\mathfrak{m}] $$
by \cite[Appendix]{katz1980galois}. Thus it suffices to show that 
$ \mathcal{J}_s(\Bar{\mathbb{F}}_\ell)[\mathfrak{m}]$ has dimension at most $1$ as a $\mathbf{T}/\mathfrak{m}$-vector space. 

There exists an injection 

$$\mathcal{J}_s(\Bar{\mathbb{F}}_\ell)[\mathfrak{m}] \hookrightarrow{} \mathrm{H}^0(X_H(N)_{/ \bar{\mathbb{F}}_\ell}, \Omega)[\mathfrak{m}]$$
constructed as in \cite[Proposition 14.7]{mazur1977modular}, and our claim follows since 
$$\mathrm{H}^0(X_H(N)_{/ \bar{\mathbb{F}}_\ell}, \Omega) \cong S_2(\Gamma_H(N), \overline{\mathbb{F}}_\ell) $$
and $ S_2(\Gamma_H(N), \overline{\mathbb{F}}_\ell)[\mathfrak{m}] \cong \mathrm{Hom}(\mathbb{T}, \overline{\mathbb{F}}_\ell)[\mathfrak{m}]$ by the Hecke-cusps duality, and hence it is of dimension at most $1$. 

\end{proof}Suppose $\ell_\mathfrak{m} \nmid 2N$. 
The $\mathfrak{m}$-primary torsion $J_\mathfrak{m}$ and its Pontryagin dual $J_\mathfrak{m}^\vee$ are modules over the localisation of the Hecke algebra $\mathbb{T}_\mathfrak{m}$. The latter is cyclic. 
\begin{cor} \label{Jmcyclic}
 The  Pontryagin dual of the $\mathfrak{m}$-primary torsion  $J_\mathfrak{m}^\vee$ is a cyclic $\mathbb{T}_\mathfrak{m}$-module.  
\end{cor}
\begin{proof}
Note that 
$$\left( J_{\mathfrak{m}} / \mathfrak{m} J_{\mathfrak{m}} \right)^{\vee} \cong \left( J_{\mathfrak{m}}[\mathfrak{m}] \right)^\vee $$
and hence $ \left( J_{\mathfrak{m}} / \mathfrak{m} J_{\mathfrak{m}}\right)^\vee $ has dimension at most one over $ \mathbb{T}_\mathfrak{m}/ \mathfrak{m} \mathbb{T}_\mathfrak{m}$ by \Cref{cyclickernel}. Since $J_{\mathfrak{m}}^\vee$ is a finitely generated over $\mathbb{T}_{\mathfrak{m}}$, it follows by Nakayama's lemma that $J_{\mathfrak{m}}^\vee$ has dimension at most one as a $\mathbb{T}_{\mathfrak{m}}$-module. 
\end{proof}

\subsection{Annihilating Ideals} In this section, we study the action of $\Gal(K_H/\Q)$ and $\mathbb{T}$ on $J_\mathfrak{m}$.

\begin{prop} \label{Galois} Assume that $\ell_\mathfrak{m} \nmid 2kN$. 
 The Galois group $\Gal(K_H/\Q)$ acts on $J_\mathfrak{m}$ through the character $\alpha_2^{-1}$.   
\end{prop}
\begin{proof}
We define a $\mathbb{T}[\GalQ]$-module homomorphism $\rho : J_\mathfrak{m} \rightarrow J_\mathfrak{m}$ by 
$$ \rho = \frac{1}{k} \displaystyle \sum_{g \in \Gal(K/\Q)} \alpha_2(g)g. $$

We establish some facts about this homomorphism. First, $ \rho(J_\mathfrak{m}) = J_{\mathfrak{m}}(\alpha_2^{-1})$, where 
$$ J_{\mathfrak{m}}(\alpha_2^{-1}) = \{ P \in J_\mathfrak{m} \ \vert g P = \alpha_2^{-1}(g)P \ \text{for all} g \in \GalQ  \}. $$
Indeed, for any $\rho(P) \in \rho(J_\mathfrak{m})$ and $h \in \GalQ$, 
$$ h \rho(P) = \frac{1}{k} \displaystyle \sum_{g \in \Gal(K/\Q)} \alpha_2(g) (hg)P  = \alpha_2^{-1}(h) \rho(P). $$
For the other inclusion, if $P \in J_\mathfrak{m}(\alpha_2^{-1})$, 
$$ \rho (P ) = \frac{1}{k} \displaystyle \sum_{g \in \Gal(K/\Q)} \alpha_2(g) gP =  \frac{1}{k} \displaystyle \sum_{g \in \Gal(K/\Q)} \alpha_2(g) \alpha_2^{-1}(g) P =  P    $$
that is. $P = \rho(P) \in \rho(J_\mathfrak{m})$. Second, a straightforward calculation shows that $\rho(P) = \rho^2(P)$ for all $P \in J_\mathfrak{m}$.

Lastly, for any $P \in J_\mathfrak{m}$, we have the decomposition 
$$ P = ( P - \rho(P) ) + \rho(P)$$
with $P - \rho(P) \in \ker(\rho)$ and $\rho (P) \in \im (\rho)$. If $P = \rho(Q)$ for some $Q \in J_\mathfrak{m}$ and $\rho(P) =0$, then applying $\rho(P) = \rho^2(P)$ we get 
$0 = \rho( P) = \rho^2(Q) = \rho(Q) =P$
and hence we obtain a direct sum decomposition 
$$ J_\mathfrak{m} = \ker(\rho) \oplus \im(\rho) = \ker(\rho) \oplus J_\mathfrak{m}(\alpha_2^{-1}). $$
As $J_\mathfrak{m}$ is a cyclic $\mathbb{T}_\mathfrak{m}$-module by \Cref{Jmcyclic}, our result follows if we show that 
$J_\mathfrak{m}(\alpha_2^{-1}) \ne 0$. 

  Suppose $J_{\mathfrak{m}} \ne 0$; otherwise our claim is trivial. Then $J[\mathfrak{m}] \ne 0$, and by \Cref{cyclickernel}, $J[\mathfrak{m}]$ has dimension exactly one and therefore, $\Gal(K_H/\Q)$ acts on $J[\mathfrak{m}]$ through a character, $\psi$. 
  From the Eichler-Shimura relation\footnote{Classically, the Eichler-Shimura relation is stated for the $X_1(N)$ model, for which it is $X^2 -T_pX + p \langle p \rangle$. Our version is for the $X_\mu(N)$ model defines in Section 2.}, the characteristic polynomial of $\Frob_p$, for a prime $p \ne \ell_\mathfrak{m}$ is 
  \begin{equation}
      X^2 - \langle p \rangle^{-1}T_pX + p \langle p \rangle^{-1}.
  \end{equation}
  Substituting, $T_p = \alpha_1(p) + p \alpha_2(p)$ and $\langle p \rangle = \alpha_1\alpha_2(p)$ we get 
  \begin{equation}
      X^2 - (\alpha_2^{-1} + \alpha_1^{-1}p)X + p \alpha_1^{-1}\alpha_2^{-1}
  \end{equation}
  with roots $\alpha_1^{-1}\chi_{\ell_\mathfrak{m}}$ and $\alpha_2^{-1}$. By the Chebotarev density theorem, the character $\psi$ is necessarily   $\alpha_1^{-1}\chi_{\ell_\mathfrak{m}}$ or $\alpha_2^{-1}$.

  As $K_H$ is unramified at $\ell_\mathfrak{m}$ and $\psi$ factors through $\Gal(K_H/\Q)$, $\psi = \alpha_2^{-1}$ since $\chi_{\ell_\mathfrak{m}}$ ramifies at $\ell_\mathfrak{m}$. Thus, 
  $$ 0 \ne J[\mathfrak{m}] = J[\mathfrak{m}](\alpha_2^{-1}) \subseteq J_\mathfrak{m}(\alpha_2^{-1})$$
  and this completes our proof. 
\end{proof}

\begin{lem} \label{diamond} Suppose $\ell_\mathfrak{m} \nmid k$.   For any $d \in G_H$, $\langle d \rangle = \chi(d)$ in $\mathbb{T}_\mathfrak{m}$.   
\end{lem}
\begin{proof}
We observe that for any $d \in G_H$, $\langle d \rangle \chi(d)^{-1} \in 1 + \mathfrak{m} \mathbb{T}_\mathfrak{m}$ since $\langle d \rangle $ and $\chi (d) $ reduce to the same element under the map 
$G_H \rightarrow k_\mathfrak{m}^\times$. Since $d \in G_H$ and $k = \vert G_H \vert$, it follows that $( \langle d \rangle \chi(d)^{-1})^k =1$. As $1 + \mathfrak{m} \mathbb{T}_\mathfrak{m}$ is a pro-$\ell_\mathfrak{m}$ group and $\ell_\mathfrak{m} \nmid k$, it follows that  $ \langle d \rangle \chi(d)^{-1} =1$.
\end{proof}

\begin{prop} \label{mprimaryannih}
Suppose $\ell_\mathfrak{m} \nmid 2kN$ and that $(\alpha_1, \alpha_2) \ne (1,1)$. Then $\mathrm{I}(E_\mathfrak{m})$  annihilates $J_\mathfrak{m}$ as a $\mathbb{T}_\mathfrak{m}$-module.    
\end{prop}
\begin{proof}
By \Cref{noTN}, \Cref{diamond} and \Cref{eisensteinideals}, it suffices to show that 
$$ T_p - \alpha_1(p) - \alpha_2(p) \langle p \rangle$$
annihilates $J_\mathfrak{m}$ for all primes $p \ne N$. 
Reduction modulo $p \nmid N$ induces an injection 
$$J_\mathfrak{m} \hookrightarrow \mathcal{J}_s(\overline{\mathbb{F}}_p) $$
where $\mathcal{J}_s$ is the special fibre of the N{\'e}ron model of $J_H(N)$ over $\Z_p$. By the Eichler-Shimura relation, $T_p$ acts on $\mathcal{J}_s(\overline{\mathbb{F}}_p) $
as $$ T_p = \langle p \rangle \Frob_p + p \Frob_p^{-1}.$$
By \Cref{Galois}, this becomes 
$$ T_p = \alpha_1(p) + \alpha_2(p) p$$
as claimed. 
\end{proof}

\subsection{$\mathfrak{m}$-primary torsion}
We end this section by proving that the $\mathfrak{m}$-primary torsion $J_{\mathfrak{m}}$, with $\mathfrak{m}$ as considered throughout this section, is cuspidal. 
\begin{thm} \label{thms6}
 Let $\mathfrak{m} \subseteq \mathbb{T}$ be an Eisenstein maximal ideal and assume that $\ell_\mathfrak{m} \nmid 6kN$. Then $J_\mathfrak{m}$ is supported on cusps.    
\end{thm}
\begin{proof}

Suppose $(\alpha_1, \alpha_2) = (1,1)$.  Then, by  \Cref{Galois}, $J_\mathfrak{m} \subseteq J_H(N)(\Q)_\tors$ and it is fixed by all Diamond operators by  \Cref{diamond}. For any $P \in J_\mathfrak{m}$ we have 
$$ \pi^*\pi_*(P) = \displaystyle \sum_{d \in G_H} \langle d \rangle P = k P$$
where $\pi : X_H(N) \rightarrow X_0(N)$ is the quotient map and $k = \vert G_H \vert $ is the degree. 
Suppose that the order of $P$, $a$, is co-prime to $k$, and thus 
$$ P = bk P = \pi^*(b \pi_*(P))$$
 for some integer $b$. As $a \pi_*P \in J_0(N)(\Q)$, and this is cuspidal by Mazur's theorem \cite{mazur1977modular}, and thus $P$ is cuspidal since cusps pullback to cusps. 

If $(\alpha_1, \alpha_2) \ne 1$, we set $\mathcal{C} := \mathcal{C}_{\Gamma_H(N)}^w(E_\mathfrak{m})$. By the Manin-Drinfeld theorem 
\begin{equation}
    \mathcal{C}_\mathfrak{m} \subseteq J_\mathfrak{m}
\end{equation}
where $  \mathcal{C}_\mathfrak{m}$ is the $\mathfrak{m}$-primary subgroup of $\mathcal{C}_\mathfrak{m}$. 

By \Cref{mprimaryannih}, $J_\mathfrak{m}$ is annihilated by $\mathrm{I}(E_\mathfrak{m})$ as a $\mathbb{T}_\mathfrak{m}$-module, and hence it follows from \Cref{Jmcyclic} that
$$ \vert J_\mathfrak{m} \vert \le \vert \mathbb{T}_m/\mathrm{I}(E_\mathfrak{m}) \vert.$$
We identify $\mathbb{T}_m/\mathrm{I}(E_\mathfrak{m}) $ with the localisation of $ \mathbb{T} \otimes \Z[\chi]/ \mathrm{I}(E_\mathfrak{m})$ at $\mathfrak{m}$, and hence it follows by \Cref{indexcalcthm} that 
$$ \vert J_\mathfrak{m} \vert \le  \vert \mathcal{C}_\mathfrak{m} \vert .  $$
\end{proof}

\section{$N$-primary torsion} \label{Nprim}
Throughout this section we take $H= \{ \pm 1 \}$ and thus we work the the Jacobian $J_\mu(N)$. 

In \cite{ohta2013eisenstein}, Ohta uses various results from \cite{mazur1984class}, \cite{mazur1986p} to prove that $J_\mu(N)(\Q)[N^\infty]$ is generated by differences of cusps. A similar approach could be generalised to show that $J_\mu(N)(\Q(\zeta_N)^+)[N^\infty]$ is cuspidal. Using Ohta's result and the action of the Fricke involution, there is much simpler way of proving this, which we present in this section. 

Let $\mathfrak{m} \subseteq \mathbb{T}_s$ be \textbf{a maximal ideal of residue characteristic $N$}. The Nebentypus of $\mathfrak{m}$ is $\epsilon_\mathfrak{m} = \chi_N^n$, where $\chi_N$ is the mod $N$ cyclotomic character and $n$ is an even integer.

We write $J$ for $ J_\mu(N)(\Q(\zeta_N)^+)[N^\infty]$ and $J_\mathfrak{m}$ for the $\mathfrak{m}$-primary torsion of $J$. It follows from \Cref{noneisenstein} that $J_\mathfrak{m} =0 $ if $\mathfrak{m}$ is not Eisenstein. For $\mathfrak{m}$ Eisenstein, we recover \Cref{eisensteinrepresentation}, but with a slightly different proof. 

\begin{lem} \label{{eisensteinrepresentation2}}
  Let $\mathfrak{m} \subseteq \mathbb{T}_s$ be an Eisenstein maximal ideal of residue characteristic $N$.  Then 
    $$ \rho_\mathfrak{m} \simeq \epsilon_{\mathfrak{m}} \oplus \chi_{N} \ \text{or} \ \rho_\mathfrak{m} \simeq 1 \oplus \epsilon_{\mathfrak{m}} \chi_{N}  $$
    where $\epsilon_{\mathfrak{m}}$ is the Nebentypus of $\mathfrak{m}$ and $\chi_{N}$ is the mod $N$ cyclotomic character. 
    \end{lem}
\begin{proof}
  Recall from the proof of \Cref{representationconstruction} that 
  \begin{equation} \label{formrep2}
    \rho_{\mathfrak{m}} \simeq \bar{\rho}_{f,\lambda}^{ss}
\end{equation}
where $f$ is some mod $N$ modular form. By \cite[Theorem 2.1]{ribet1994report}, there exists $g \in S_{N+1} \left( \Gamma_1(1), k_\mathfrak{m} \right)$ with
isomorphism Galois representation to that of $f$. Applying the previous argument of \Cref{repdecomp}, the representation of $g$ is as claimed\footnote{In this paper, we focused on representations of weight $2$ forms, but the Deligne-Serre constructions \cite{deligne1974formes} are for arbitrary weight, and one can show that the same properties hold.}. 
\end{proof}

\begin{cor} \label{Heckopsmodm}
   Let $\mathfrak{m} \subseteq \mathbb{T}_s$ be an Eisenstein maximal ideal and $\ell_{\mathfrak{m}} \nmid 2N$. If $ \rho_\mathfrak{m} \simeq \alpha_1 \oplus \alpha_2 \chi$, where $(\alpha_1, \alpha_2) = (\epsilon_\mathfrak{m}, 1)$ or $  (1, \epsilon_\mathfrak{m})$ with $\epsilon_\mathfrak{m}$ the Nebentypus of $\mathfrak{m} $ and $\chi$ is the mod $\ell_\mathfrak{m}$ cyclotomic character, then:
   \begin{itemize}
       \item[(i)] $\langle d \rangle \equiv \epsilon_\mathfrak{m}(d) \mod{\mathfrak{m}}$ for all $d \in G_H$;\\
       \item[(ii)] $T_p \equiv \alpha_1(p) + \alpha_2(p) p \mod{\mathfrak{m}}$ for all primes $ p \nmid N \ell_\mathfrak{m}$.
   \end{itemize}
\end{cor}
\begin{proof}
  The first claim follows from the construction of $\rho_\mathfrak{m}$, since $\epsilon_\mathfrak{m}$ is the reduction of the Nebentypus of some $f$ as in \eqref{formrep}. The second claim follows from the above decomposition and \Cref{representationconstruction}. 
\end{proof}

We use this decomposition to understand Galois action on $J_\mathfrak{m}$
\begin{prop}
 The Galois group $\Gal(\Q(\zeta_p)^+/\Q)$ acts through $\epsilon_\mathfrak{m}^{-1}$ on $J_\mathfrak{m}$.
\end{prop}
\begin{proof}
    Let $G' :=\Gal(\Q(\zeta_p)^+/\Q)$. As it the proof of \Cref{Galois}, we find that the $\mathbb{T}[G']$ module homorphism
    $\rho : J_\mathfrak{m} \rightarrow J_\mathfrak{m}$ 
    defined by 
$$ \rho = \frac{1}{k} \displaystyle \sum_{g \in \Gal(K/\Q)} \epsilon_\mathfrak{m}(g)g $$
gives the decomposition 
$$ J_\mathfrak{m} = \ker(\rho) \oplus \im(\rho) = \ker(\rho) \oplus J_\mathfrak{m}(\epsilon_\mathfrak{m}^{-1}). $$
As before, it suffices to show that Galois acts through $\epsilon_\mathfrak{m}^{-1}$ on the kernel 
$$J[\mathfrak{m}] := J_\mathfrak{m}(\mathfrak{m}.)$$
Diagonalising the Galois action on $J[\mathfrak{m}]$, suppose it acts through a character $\psi$  on a one dimensional subspace of $J[\mathfrak{m}]$. As in the proof of \Cref{Galois}, the Eichler Shimura relation and Chebotarev density, combined with \Cref{Heckopsmodm} gives $\psi$ is $\epsilon_\mathfrak{m}^{-1} = \chi_N^{-n}$ or $\chi_N$. As $\psi$ is even, since $\Q(\zeta_N)^+$ is real, it follows that $\psi = \epsilon_\mathfrak{m}^{-1}$.
\end{proof}

Diamond operators act on $J_\mathfrak{m}$ through $\epsilon_\mathfrak{m}$, more precisely through a lift of this, by \Cref{diamond}. Decomposing $J$ with respect to the action of Diamond operators we get 
$$J = \bigoplus_{j, \text{even}}J^j $$
where Diamond operators act through $\chi_N^j$ on $J^j$. 
It follows that 
$$J^j = \bigoplus_{\mathfrak{m}, \epsilon_\mathfrak{m} = \chi_N^j} J_\mathfrak{m}. $$
If $\mathfrak{m}$ is not Eisenstein, $J_\mathfrak{m} = 0 $ by \Cref{noneisenstein}. If $\mathfrak{m}$ is Eisenstein, then the Galois action on $J_\mathfrak{m}$ is through $\chi_N^j$ or $1$, and hence we obtain a decomposition 
\begin{equation} \label{galdecomp}
J = \bigoplus_{j \ \text{even}} \left( J^j_0 + J^j_j \right)     
\end{equation}
where the Galois group acts through $1$ on $J_0^j \subseteq J^i$, and it acts through $\chi_N^j$ on $J_j^j$. 
\begin{prop} \label{ALdecomp}
 For any prime $N \ge 5$, we have 
 $$J_\mu(N)(\Q(\zeta_p)^+) = J_\mu(N)(\Q) + w J_\mu(N)(\Q) $$
where $w$ is the Fricke involution on $J_\mu(N)$. 
\end{prop}
\begin{proof}
From the decomposition \eqref{galdecomp}, it suffices to show that $ w(J^j_0) = J^j_{-j}$. The isomorphism is induced by the Fricke involution. 
\end{proof}
\begin{thm} \label{J1N}
For any prime $N \ge 5$ we have 
$$ J_\mu(N)(\Q(\zeta_N)^+)[N^\infty]  = C_1(N)[N^\infty]$$
where $C_1(N)$ is the cuspidal group of $J_\mu(N)$. 
\end{thm}
\begin{proof}
 Recall that 
 $$ J_\mu(N)(\Q)[N^\infty] = C_1(N)(\Q)[N^\infty]$$
by Ohta's result \cite{ohta2013eisenstein}. Combining this with \Cref{ALdecomp} proves our claim. 
\end{proof}

\section{Proof of Theorem \ref{mainthm}} \label{proof1}
Suppose $p \nmid 6k$ is a prime number. If $p = N$, $$J_H(N)(K_H)[N^\infty] = C_H(N)[p^\infty] $$
by \Cref{J1N} and the following lemma. 

\begin{lem}
 Suppose  $J_\mu(N)(\Q(\zeta_N)^+)[N^\infty]$ is supported on cusps. Then $J_H(N)(K_H)[N^\infty]$ is supported on cusps.    
\end{lem}
\begin{proof}
    Suppose $P \in J_H(N)(K_H)[N^\infty] $. The quotient map $ \pi : J_\mu(N) \rightarrow J_H(N) $ is defined over $\Q$, and hence $$ \pi^*P \in J_\mu(N)(K_H)[N^\infty] \subseteq  J_\mu(N)(\Q(\zeta_N)^+)[N^\infty].$$
    This is cuspidal by \Cref{J1N}, and so 
    $$ \pi_*\pi^* = \vert H \vert \cdot P $$
    is cuspidal. The order of $P$ is a power of $N$, and hence coprime to $\vert H \vert \mid  \frac{N-1}{2}$, and hence $P$ is cuspidal. 
\end{proof}

For  $p \ne N$, we recall that 
$$J_{H}(N)(K_H)[p^\infty] = \bigoplus_{\mathfrak{m} \mid p} J_\mathfrak{m}.$$
If $\mathfrak{m}$ is not Eisenstein, the $J_\mathfrak{m} = 0$ by \Cref{noneisenstein}, and if it is Eisenstein then $J_\mathfrak{m}$ is generated by differences of cusps by \Cref{thms6}.

\section{Proof of Theorem \ref{mainthm2}} \label{proof2}
Consider the quotient map
$$ \pi : X_\mu(N) \rightarrow X_H(N) $$
of degree $d = \vert H \vert = \frac{N-1}{2k}$. 
Note that $\pi$ induces pullback and pushforward maps on the Jacobians 
$$ \pi^* : J_H(N) \rightarrow J_\mu(N) \ \text{and} \ \pi_* : J_\mu(N) \rightarrow J_H(N).$$
Given any $P \in J_H(N)(\Q)_\tors $, 
$$ \pi^*P \in J_\mu(N)(\Q)_\tors$$
since $\pi$ is defined over $\Q$. It follows from Ohta's result that $\pi^*P$ is cuspidal or $2$-primary. Moreover, pushingforward we find 
$$ \pi_*\pi^*P = dP. $$
Thus if the order of $P$ is coprime to $2d$, it follows that $P$ is cuspidal.  

\bibliographystyle{amsplain} 

\bibliography{ref}

\end{document}